\documentclass[10pt,a4paper]{amsart}
\usepackage{fullpage} 
\usepackage{amsmath}
\usepackage{amsthm}
\usepackage{amssymb}
\usepackage{mathtools}
\usepackage[only,mapsfrom]{stmaryrd}
\usepackage{graphicx}
\usepackage{cancel} 
\usepackage{color} 
\usepackage[all]{xy} 
\usepackage{tikz}
\usetikzlibrary{arrows,calc}
\usetikzlibrary{cd}
\usepackage{nicefrac}
\usepackage{enumitem}
\usepackage[colorlinks,citecolor=blue,linkcolor=blue,urlcolor=blue,filecolor=blue,breaklinks]{hyperref}
\usepackage{caption}
\usepackage{comment}
\usepackage{tensor}

\numberwithin{equation}{section}
\numberwithin{figure}{section}

\newtheorem{thm}{Theorem}[section]
\newtheorem{athm}{Theorem}

\newtheorem{lem}[thm]{Lemma}
\newtheorem{prop}[thm]{Proposition}
\newtheorem{cor}[thm]{Corollary}

\newtheorem*{thm*}{Theorem}
\newtheorem*{conj*}{Conjecture}
\newtheorem*{cor*}{Corollary}
\newtheorem*{ques*}{Question}
\newtheorem*{claim*}{Claim}

\theoremstyle{definition}
\newtheorem{rem}[thm]{Remark}
\newtheorem{defn}[thm]{Definition}

\newtheorem{ex}[thm]{Example}

\newtheorem*{rem*}{Remark}

\newcommand{\cC}{\mathcal{C}}
\newcommand{\cD}{\mathcal{D}}
\newcommand{\cE}{\mathcal{E}}

\newcommand{\cG}{\mathcal{G}}
\newcommand{\cH}{\mathcal{H}}

\newcommand{\cK}{\mathcal{K}}
\newcommand{\cL}{\mathcal{L}}

\newcommand{\cO}{\mathcal{O}}

\newcommand{\cS}{\mathcal{S}}
\newcommand{\cT}{\mathcal{T}}
\newcommand{\cU}{\mathcal{U}}
\newcommand{\cV}{\mathcal{V}}

\newcommand{\cZ}{\mathcal{Z}}

\newcommand{\bC}{\mathbb{C}}

\newcommand{\bN}{\mathbb{N}}

\newcommand{\bZ}{\mathbb{Z}}

\newcommand{\GU}[0]{\cG^{(0)}}

\newcommand{\Aut}{\mathrm{Aut}}

\newcommand{\supp}{\mathrm{supp}}

\newcommand{\incl}[3][right]%
{%
\draw[<-,>=#1 hook] #2 to ($ #2!0.5!#3 $);
\draw[->] ($ #2!0.5!#3 $) to #3;%
}
\newcommand{\inclusion}[5][right]%
{%
\draw[<-,>=#1 hook] #4 to ($ #4!0.5!#5 $) node[#2,font=\small]{#3};
\draw[->,>=stealth'] ($ #4!0.5!#5 $) to #5;%
}

\renewcommand{\geq}{\geqslant}
\renewcommand{\leq}{\leqslant}

\title{The Kan--Thurston theorem, twisted groupoids, and applications to $C^*$-algebras}

\author{Xin Ma}
\address{Institute for Advanced Study in Mathematics, Harbin Institute of Technology, Harbin, 150001, P.R. China}
\email{xma17@hit.edu.cn}

\author{Jianchao Wu}
\address{Shanghai Center for Mathematical Sciences, Jiangwan Campus, Fudan University, No.2005 Songhu Road, Shanghai, 200438, P.R. China}
\email{jianchao\_wu@fudan.edu.cn,xiaoleiwu@fudan.edu.cn,mfzhao22@m.fudan.edu.cn}

\author{Xiaolei Wu}

\author{Mengfei Zhao}


\date{November 2026}

\begin{document}

\begin{abstract}
We establish a Kan--Thurston theorem for minimal effective  \'etale groupoids. More precisely, for any path-connected countable CW complex $Y$, we construct  minimal effective \'etale groupoids so that their homology agrees with that of $Y$. We obtain this realization in two geometrically different settings: one by an ample groupoid with Cantor unit space, and the other by an \'etale groupoid with compact connected unit space.  Our proof uses the recent twisted topological groupoid construction of Palmer and the third-named author. We also establish results on the almost elementariness of these twisted
groupoids. Combining this with explicit computations of the $K$-theory
of the associated groupoid $C^*$-algebras, we show that
a large class of classifiable $C^*$-algebras admit almost elementary groupoid
models.
\end{abstract}
\maketitle

\section*{Introduction}
The classical Kan--Thurston theorem says that the integral homology of a path-connected CW complex can be realized as the homology of a discrete group.  Since the work of Kan and Thurston, this realization principle has been strengthened and generalized in several directions.  Baumslag--Dyer--Heller and Baumslag--Dyer--Miller developed group-theoretic refinements with finiteness control. Maunder gave a short proof \cite{KanThurston76,BauDyHe80,BauDyMi83,Maunder1981}.  There are also variants outside the original category of discrete groups: McDuff proved that every connected homotopy type can be realized by the classifying space of a discrete monoid, and Fiedorowicz gave a categorical approach to classifying spaces of monoids and categories \cite{McDuff1979,Fiedorowicz1984}.  In geometric group theory, Hausmann realized the homology of finite complexes by that of duality groups \cite{Hausmann1986}, Leary--Nucinkis treated classifying spaces for proper actions \cite{LearyNucinkis2001}, Leary proved a metric Kan--Thurston theorem using locally CAT(0) cubical complexes \cite{Leary2013}, and Kim further improved this to the CAT(0) cubical duality group setting \cite{Kim2015}.

We use the following form of the Kan--Thurston theorem.

\begin{thm}[Kan--Thurston \cite{KanThurston76}]\label{thm:classical-KT}
Let $Y$ be a path-connected countable CW complex. Then there exists
a countable discrete group $\Gamma_Y$ such that
\[
H_n(\Gamma_Y;\mathbb Z)\cong H_n(Y;\mathbb Z)
\]
for every $n\geq 0$.
\end{thm}

The main result of this paper is a Kan--Thurston theorem for topological groupoids.  More precisely, we show that every path-connected countable CW complex has the integral homology of an effective minimal \'etale groupoid. Effective, minimal and \'etale groupoids are important in the study of $C^*$-algebras and topological full groups. For the second-countable locally compact Hausdorff \'etale groupoids considered here, Renault's reconstruction theorem recovers an effective groupoid $\cG$ from the Cartan pair
$(C_r^*(\cG),C_0(\cG^{(0)}))$ \cite{Renault2008}.  For a minimal effective ample groupoid with Cantor unit space, Matui's reconstruction theorem recovers $G$ from its topological full group or its commutator subgroup \cite{Matui2012,Matui2015}.

Groupoid homology was introduced by Crainic and Moerdijk \cite{CrainicMoerdijk2000}, and developed in the ample setting by Matui \cite{Matui2012,Matui2016}. In this paper we prove a Kan--Thurston realization theorem for \'etale groupoids, both with Cantor unit spaces and with connected unit spaces.

For \'etale groupoids with connected unit spaces, we use Crainic--Moerdijk homology with coefficients in the constant sheaf $\underline{\bZ}_{\cG^{(0)}}$, whose sections are locally constant integer-valued functions, with each arrow acting as the identity on the stalk $\bZ$. We abbreviate this coefficient sheaf to
$\underline{\bZ}$ and write the resulting homology as $H_n(\cG;\underline{\bZ})$. For possibly infinite-dimensional unit spaces, we use the formulation of Deeley and Willett \cite[Appendix~A]{DeeleyWillett2025}. See Section~\ref{sec:connected-unit-space}.

For an ample groupoid $\cG$, we use Matui's homology with coefficients in the discrete abelian group $\bZ$, denoted by $H_n(\cG;\bZ)$. It is computed from the chain groups $C_c(\cG^{(n)},\bZ)$ \cite[Section~3.1]{Matui2012}. See Section~\ref{sec-ample}. In the ample case, Matui's homology agrees with this sheaf-theoretic homology \cite[Section~2.2]{BonickeDellAieraGabeWillett2023}.

\begin{athm}\label{thm:groupoid-KT-main}
Let $Y$ be a path-connected countable CW complex. Then the following holds.
\begin{enumerate}[label=\textup{(\roman*)}]
\item There exists an effective, minimal, ample, purely infinite groupoid $\cG_Y^{\mathrm{amp}}$ with a Cantor unit space such that
\[
 H_n(\cG_Y^{\mathrm{amp}};\bZ)
 \cong H_n(Y;\bZ)
\]
for every $n\geq 0$.
\item There exists an effective, minimal \'etale groupoid $\cG_Y^{\mathrm{con}}$ with a compact connected unit space such that
\[
 H_n(\cG_Y^{\mathrm{con}};\underline{\bZ})
 \cong H_n(Y;\bZ)
\]
for every $n\geq 0$.
\end{enumerate}
\end{athm}
These constructions are based on the   twisted topological groupoid construction in \cite{PW25,WuZhaoMa2026}. The first construction starts from the graph groupoid $\cG_{E_\infty}$ of the graph $E_\infty$ with one vertex and countably many loop edges \cite{NylandOrtega2021}.  This is an effective minimal ample purely infinite groupoid with Cantor unit space, its reduced groupoid $C^*$-algebra is $\mathcal O_\infty$, and its homology coincides with that of a point.  Given a countable group $\Gamma$ acting on a countable set $T$, we form the finite-support product groupoid $T\cG_{E_\infty}$ and the twisted topological groupoid $T\cG_{E_\infty}\rtimes\Gamma$. The latter construction generalizes that of a reduced wreath product of groups. The homology of these two groupoids is as follows: 
\[
 H_n(T\cG_{E_\infty};\bZ)\cong
 \begin{cases}
  \bZ,&n=0,\\
  0,&n\geq 1,
 \end{cases}
 \qquad
 \text{and } H_n(T\cG_{E_\infty}\rtimes\Gamma;\bZ)
 \cong H_n(\Gamma;\bZ)
\]
When $T=\Gamma$ and $\Gamma$ acts by left multiplication, the resulting groupoid is effective, minimal, ample and purely infinite, with Cantor unit space.

The second construction is a connected-unit-space analogue.  Let $\cH$ be the groupoid model for the Jiang--Su algebra constructed by Deeley--Putnam--Strung from a minimal homeomorphism of an infinite compact connected point-like space \cite{DeeleyPutnamStrung2018}.  The groupoid $\cH$ is principal and minimal, its unit space is connected, and its homology is that of a point.    Given a countable group $\Gamma$ acting on a countable set $T$, we form the finite-support product groupoid $T\cH$ and the twisted topological groupoid $T\cH\rtimes\Gamma$. The homology of these two groupoids is as follows: 
\[
 H_n(T\cH;\bZ)\cong
 \begin{cases}
  \bZ,&n=0,\\
  0,&n\geq 1,
 \end{cases}
 \qquad \text{and }
 H_n(T\cH\rtimes\Gamma;\bZ)
 \cong H_n(\Gamma;\bZ).
\]
Taking $T=\Gamma$ with the left $\Gamma$ multiplication gives an effective minimal \'etale groupoid with compact connected unit space. 

In addition, motivated by recent progress on the interpretation of $\cZ$-stability for groupoid $C^*$-algebras by dynamical properties such as almost finiteness, pure infiniteness and almost elementariness, introduced in \cite{D}, \cite{Matui2015}, \cite{M4} and \cite{M-W}, we establish almost elementariness and pure infiniteness results for the groupoid $C^*$-algebra of twisted groupoids studied in \cite{PW25,WuZhaoMa2026}. In particular, these unique tracial or traceless $C^*$-algebras are classifiable by their $K$-theory in \cite{CGSTW,EGLN,GLN2020a,GLN2020b,TWW, Phillips2000classification}. Therefore, we demonstrate that the groupoid $\Gamma\cH\rtimes\Gamma$ provides almost elementary groupoid models for a large class of classifiable $C^*$-algebras. The following is a summary of Corollary \ref{GHG is ae}, Theorem \ref{thm: K-group isomorphism}, \ref{thm: pure inf} and \ref{thm: pure inf K}. 

\begin{athm}
    Let $\cE$ be either the groupoid model $\cH$ for the Jiang--Su algebra $\cZ$ or the groupoid model $\cG_{E_\infty}$ for $\cO_\infty$ (see \S \ref{sec:connected-unit-space} and \S \ref{Cuntz algebras and their groupoid models}), and $\Gamma$ a countable discrete amenable group. Then $\Gamma\cE\rtimes \Gamma$ is almost elementary. Therefore, its $C^*$-algebra $A=C^*_r(\Gamma\cE\rtimes \Gamma)$ is either $\cZ$-stable and unique tracial, or purely infinite. So $A$ is classifiable by the ordered $K$-theory of $A$. Moreover, one has  \[ K_j(C^\ast_r(\Gamma\cE\rtimes \Gamma)) \cong K_j(C^\ast_r(\Gamma)), ~~ j=0,1 \]
        induced by the canonical embedding map $\iota: C^*_r(\Gamma)\to C^*_r(\Gamma\cE\rtimes\Gamma)$. 
        In particular, we have 
        \[ K_j(C^\ast_r(\Gamma\cE\rtimes \Gamma)) \otimes_{\bZ} \bC \cong \bigoplus_{i\geq 0} H_{2i+j}(\Gamma; F\Gamma) \cong \bigoplus_{i\geq 0} \bigoplus_{\substack{[\gamma_n] \text{ is a finite} \\\text{ conjugacy class} \\ \text{ of }\Gamma}} H_{2i+j}(Z(\gamma_n); \bC) , ~~j=0,1.\]
        where $F\Gamma$ is the complex vector space generated by finite-order elements in $\Gamma$, on which $\Gamma$ acts by conjugation (so $F\Gamma = \bC$ if $\Gamma$ is torsion-free).
\end{athm}

We also describe the positive cone $K_0(A)^+$ in Proposition \ref{prop: positive cone} in the case that $A$ is unique tracial and provide examples in Example \ref{ex: examples}.

\subsection*{AI disclosure.}  AI tools were used solely to assist with language editing, proofreading, literature searches, and simplification of some of our arguments during the preparation of this manuscript. The authors take full responsibility for the mathematical content, correctness, and final version of the paper.

\subsection*{Acknowledgments.}
XM is supported by NSFC No. 12571133.  JW and XW are currently members of LMNS at Fudan University. JW is supported by National Key R\&D Program of China 2022YFA100700 and NSFC No. 12231005. XW is supported by NSFC No.
12671087. We thank Hiroki Matui for some helpful discussions at the beginning of this project in September 2025.

\section{Topological groupoids}

In this section, we recall the basics of topological groupoids. See \cite{Matui15,Renault1980} for more information. 

A groupoid is a small category whose morphisms are all invertible. We write $\cG$ for the set of morphisms and
identify the unit space $\cG^{(0)}$ with the subset of
identity morphisms. By definition, a groupoid $\cG$ comes equipped with range and source maps $r \colon \cG \to \cG^{(0)}$, $s \colon \cG \to \cG^{(0)}$, a multiplication map
\[
\cG \tensor[_s]{\times}{_r} \cG = \{ (g_1,g_2)\mid s(g_1) = r(g_2)\} \longrightarrow \cG, \qquad (g_1,g_2) \longmapsto g_1g_2
\]
and an inversion map $\cG \to \cG \colon g \mapsto g^{-1}  $ satisfying $r(g^{-1}) = s(g), s(g^{-1}) =r(g), gg^{-1} = r(g)$ and $g^{-1} g = s(g)$. These structure maps satisfy the usual
category axioms \cite[\S 1.1]{Renault1980}.

\begin{defn}
A \emph{topological groupoid} is a groupoid equipped with a topology making the composition and inversion maps continuous. Throughout the paper, we assume that $\cG$ and
its unit space $\cG^{(0)}$ are locally compact and
Hausdorff.
\end{defn}

\begin{defn}
A topological groupoid $\cG$ is called \emph{\'etale} if it is a second countable locally compact Hausdorff groupoid such that the source and range maps are local homeomorphisms.
\end{defn}

We note that the definition implies that the unit space $\cG^{(0)}$ of an \'etale groupoid is an open subspace of the whole space $\cG$.

\begin{defn}
An open subspace $U \subseteq \cG$ is called an \emph{open bisection} if the restricted range and source maps $r|_U \colon U\to r(U)$ and $s|_U \colon U\to s(U)$ are homeomorphisms.
\end{defn}

If the groupoid $\cG$ is \'etale, then $\cG$ has a basis for its topology consisting of open bisections. We note that open bisections are always locally compact and Hausdorff because they are homeomorphic to open subspaces of the unit space. For $x\in \cG^{(0)}$, the set $r(\cG x) := \{r(gx) \mid g\in \cG\}$ is called the \emph{$\cG$-orbit} of $x$. 

\begin{defn}
Let $\cG$ be a topological groupoid, it is \emph{minimal} if  every $\cG$-orbit is dense in $\cG^{(0)}$.    
\end{defn}

\begin{defn}
A topological groupoid $\cG$ is called \emph{ample} if it is \'etale and its unit space $\cG^{(0)}$ is totally disconnected.
\end{defn}

\begin{ex}[{cf.\ \cite[Definition I.1.7]{Renault1980}}]
\label{ex:semi-direct-product}
Let $\cG$ be a topological groupoid and let $\Gamma$ be a discrete countable group acting on $\cG$ from the left via a homomorphism $\tau \colon \Gamma \to \mathrm{Aut}(\cG)$. We can then form the semidirect product $\cG \rtimes_\tau \Gamma$ on the product space $\cG \times \Gamma$ with the following groupoid structure: $(g, \gamma) $ and $ (g', \gamma')$ are composable if and only if $g$ and $\tau(\gamma)(g')$ are composable, in which case the multiplication is given by
\[
(g, \gamma) \cdot (g', \gamma') = (g \cdot \tau(\gamma)(g'),\gamma \gamma').
\]
Inversion is given by
\[
(g,\gamma)^{-1} = (\tau(\gamma^{-1})(g^{-1}),\gamma^{-1}).
\]
The range and source maps are given by 
\[
r((g,\gamma)) = (r(g),1_\Gamma) \quad\text{and}\quad s((g,\gamma)) = (\tau(\gamma^{-1})(s(g)),1_\Gamma),
\]
where $1_\Gamma$ denotes the identity element of $\Gamma$. Note that the unit space of $\cG \rtimes_\tau \Gamma$ is the subspace $\cG^{(0)} \times \{1_\Gamma\}$ of the product space $\cG \times \Gamma$, so it is homeomorphic to $\cG^{(0)}$; in particular it is locally compact and Hausdorff. Moreover, it follows directly from the definitions that if $\cG$ is an \'etale (resp.\ ample) groupoid, then $\cG \rtimes_\tau \Gamma$ is also \'etale (resp.\ ample).

Finally, we note that there is a natural projection $\pi \colon \cG \rtimes_\tau \Gamma \to \Gamma$ given by $\pi(g, \gamma) = \gamma$.
\end{ex}

\begin{defn}\label{defn:effective}
An \'etale groupoid is called \emph{principal} if $\cG' =\cG^{(0)}$. When the interior of $\cG'$ is $\cG^{(0)}$, we say that $\cG$ is \emph{effective}. Here $\cG'=\{g\in \cG \mid r(g)=s(g)\}$. It is called \textit{essentially principal} if for any $\cG$-invariant probability measure, the set of points with the trivial isotropy group has full measure.
\end{defn}

\begin{defn}
   Let $\cG$ be an effective ample groupoid whose unit space is a Cantor set.

   (1) A clopen set $A\subset \cG^{(0)}$ is said to be properly infinite if there exist compact open bisections $U,V\subset \cG$ such that $s(U)=s(V)=A$, $r(U)\cup r(V)\subset A$ and $r(U)\cap r(V)=\emptyset$.

   (2) We say that $\cG$ is purely infinite if every clopen set $A\subset\cG^{(0)}$ is properly infinite.
\end{defn}

\section{Twisted topological groupoids}\label{sec:twist-top-gro}

Given a topological groupoid $\cG$, following Palmer--Wu \cite[Remark~2.15]{PW25}, we define the finite-support product groupoid $T\cG$ as well as the twisted topological groupoid $T \cG \rtimes \Gamma$ in this section; see also
\cite[Definition~3.1]{WuZhaoMa2026}. We then discuss its basic properties.

Throughout this section, let $\cG$ be an \'etale groupoid with compact unit
space $\cG^{(0)}$, let $T$ be a nonempty countable set, and let $\Gamma$ be a discrete group acting on the set $T$. 

Let $\cG$ be an \'etale groupoid. We can consider the infinite product set $\prod_T \cG$. We view an element $f\in \prod_T \cG$ as a map $f \colon T\to \cG$. 

We introduce the following notation.  Let $\{t_1, \dots ,t_k\}$ be a finite subset of $T$ and let $A_1$, $A_2$, $\dots$, $A_k$ be subsets of ${\cG}$, we define a subset $\mathcal{O}(A_1, \dots, A_k; t_1, \dots, t_k)$ of $\prod_T \cG$ by
$$\{f\in \prod_T \cG \mid f(t_i) \in A_i \text{ for } i\in \{1,\dots, k\} \text{, and } f(t) \in \cG^{(0)} \text{ for }  t \in T-\{t_1, \dots, t_k\}\}.$$

Let $\mathcal{O}$ be the collection of all open sets of $\cG$. Let us first recall the following construction of \textit{finite-support product} of $\cG$ corresponding to a countable set $T$ from \cite[Remark 2.15]{PW25} and \cite[Section 3]{WuZhaoMa2026}. 
\begin{defn}
\label{defn:groupoid-svg}
Let $T$ be a countable set, and $\cG$ be an \'etale groupoid with compact unit space.  The \textit{finite-support product} $T\cG$ of $\cG$ corresponding to $T$ is defined as follows:
\begin{enumerate}
\item Unit space: $(T\cG)^{(0)}:=\prod_T \cG^{(0)}$.
\item Morphism space: $T\cG:=\{ f \in \prod_T \cG \mid f(t) \in \cG^{(0)} \text{ for all but finitely many } t\in T\}$.
\item Topological basis: $T\mathcal{O}:=\{\mathcal{O}(O_1,\dots,O_k;t_1,\dots,t_k) \mid O_i\in \mathcal{O},\text{for }i\in\{1,\dots,k\}, \text{and } \{t_1,\dots,t_k\}\subset T\}$.
\end{enumerate}

With the source map $s_T(f)(t):=s(f(t))$ and the range map $r_T(f)(t):=r(f(t))$ for all $t\in T$. And if $f_1$ and $f_2$ lie in $T\cG$ such that $s_T(f_2)=r_T(f_1)$, then the multiplication for $f_1$ and $f_2$ is defined by $(f_2\circ f_1)(t):=f_2(t)\cdot f_1(t)$ for all $t\in T$.
\end{defn}

\begin{rem}\label{unit space of TG}
    As a set, the unit space of $T\cG$ is just the infinite product $\prod_T\cG^{(0)}$. After we equip $T\cG$ with the topological basis $T\mathcal{O}$, the induced topology on the unit space $(T\cG)^{(0)}$ coincides with the product topology on $\prod_T\cG^{(0)}$. Since we assumed that the unit space $\cG^{(0)}$ is compact, the unit space $T\cG^{(0)}$ is also compact.  Moreover, if $\cG^{(0)}$ is Hausdorff (resp. second countable, compact, totally disconnected), so is $(T\cG)^{(0)}$. Recall that by definition the unit space of a topological groupoid needs to be locally compact. This forces us to assume that the unit space of $\cG$ is compact.
\end{rem}

Let us now recall the twisted topological groupoid. Assume that  $\Gamma$ is a countable group acting  on a countable set $T$. This action induces an action of $\Gamma$ on $T\cG$: given $\gamma \in \Gamma$, let $\tau_\gamma : T\cG \rightarrow T\cG$ be the isomorphism of groupoid $T\cG$ defined by:
    \[[\tau_\gamma(f)](t):=f(\gamma^{-1}t), \text{ for } f\in T\cG \text{ and } t \in T.\]
    And we denote the action by $\gamma \cdot f:=\tau_\gamma(f)$, for $f\in T\cG$ and $\gamma \in \Gamma$. With this action, one can consider the semidirect product $T\cG\rtimes_\tau \Gamma$ (cf. Example \ref{ex:semi-direct-product}). We shall abbreviate $T\cG\rtimes_\tau \Gamma$ by $T\cG\rtimes \Gamma$ when the action is clear from the context.
    
    \begin{defn}
    Let $\Gamma$ be a countable group acting on a countable set $T$ and let $\cG$ be an \'etale groupoid with compact unit space. Then the \emph{twisted topological groupoid} is defined by $T\cG\rtimes \Gamma$.
\end{defn}
    
    Recall that the source map $s_{\Gamma}$ of $T\cG\rtimes \Gamma$  is defined by $s_{\Gamma}(f,\gamma)=(\gamma^{-1}\cdot s(f),1_{\Gamma})$, and  the range map $r_{\Gamma}(f,\gamma)=(r(f),1_{\Gamma})$. 
The topology on $(T\cG)\rtimes \Gamma$ is just the product topology, and so the topological basis consists of $\mathcal{O}(O_1,\dots ,O_k;t_1,\dots,t_k)\times\{\gamma\}$ for all $\mathcal{O}(O_1,\dots ,O_k;t_1,\dots,t_k)\in T\mathcal{O}$ and $\gamma\in \Gamma$. 

\begin{rem} \label{TG is a subgroupoid}
    The groupoid $T\cG$ can be viewed as a subgroupoid of $T\cG\rtimes \Gamma$ by identifying $f\in T\cG$ with $(f, 1_{\Gamma})\in T\cG\rtimes \Gamma$. And the unit space of $T\cG\rtimes \Gamma$ is $T\cG^{(0)}\times \{1_\Gamma\}$ which is the same as the unit space of $T\cG$.
\end{rem}

Both groupoids inherit several properties
from $\cG$. We recall the relevant results from \cite{WuZhaoMa2026}. 

\begin{prop}\cite[Proposition 3.5]{WuZhaoMa2026}\label{from G to TG}
    Let $\cG$ be an \'etale groupoid with compact unit space and $T$ be a countable set, then:
\begin{enumerate}
    \item  $T\cG$ is \'etale.

    \item  If $\cG$ is ample, so is $T\cG$.

    \item  If $\cG$ is minimal, so is $T\cG$.

    \item \label{prop:GtoTG-p-ep} If $\cG$ is  principal (resp. effective), so is $T\cG$.
    \end{enumerate}
\end{prop}

\begin{prop}\cite[Proposition 3.8]{WuZhaoMa2026}\label{from G to TGxGamma}
    Let $\Gamma$ be a countable group that acts on a countable set $T$, and let $\cG$ be an \'etale groupoid with compact unit space. Then, 
    \begin{enumerate}
        \item $T\cG\rtimes \Gamma$ is \'etale.
        \item  If $\cG$ is ample, so is $T\cG\rtimes \Gamma$.
        \item If $\cG$ is minimal, so is $T\cG\rtimes \Gamma$.
        \item \label{prop:tgg-case-ep} Suppose that $\Gamma$ acts faithfully on $T$. If $\cG$ is effective and $\cG^{(0)}$ has no isolated points, then $T\cG\rtimes \Gamma$ is effective. 
        \item \label{prop:tgg-case-ep2}Suppose that $\Gamma$ is an infinite group acting freely on $T$.  If $\cG$ is effective and $\cG^{(0)}$ has at least two points, then $T\cG\rtimes \Gamma$ is effective.

    \end{enumerate}    
\end{prop}  

\begin{prop}\label{GT purely infinite}Let $\Gamma$ be a countable group that acts on a countable set $T$, and let $\cG$ be an ample groupoid whose unit space is a Cantor set. If $\cG$ is purely infinite and $\Gamma$ acts on $T$ faithfully, then $T\cG$ and $T\cG\rtimes\Gamma$ are also purely infinite.
\end{prop}
\begin{proof}

By Proposition \ref{from G to TG} and Proposition \ref{from G to TGxGamma}, both $T\cG$ and $T\cG\rtimes \Gamma$ are effective ample groupoids with Cantor unit space. 

Consider a nonempty clopen cylinder
$\mathcal O(A_1,\ldots,A_k;t_1,\ldots,t_k)$.
Since $T\ne\varnothing$, we may assume that $k\geq1$,
adding an unrestricted coordinate if necessary.
As $\cG$ is purely infinite, there exist compact open
bisections $U,V\subseteq\cG$ such that
$$
 s(U)=s(V)=A_1,\qquad
 r(U)\cup r(V)\subseteq A_1,\qquad
 r(U)\cap r(V)=\varnothing.
$$
The compact open bisections
$$
 \mathcal O(U,A_2,\ldots,A_k;t_1,\ldots,t_k)
 \quad\text{and}\quad
 \mathcal O(V,A_2,\ldots,A_k;t_1,\ldots,t_k)
$$
therefore have the common source
$\mathcal O(A_1,\ldots,A_k;t_1,\ldots,t_k)$
and disjoint ranges contained in this cylinder.
Thus every nonempty clopen cylinder is properly infinite.

For a finite disjoint union of clopen cylinders, take the
corresponding finite unions of these bisections.
They are again compact open bisections, since their sources
and ranges lie in pairwise disjoint cylinders.
Consequently, every clopen subset of $(T\cG)^{(0)}$
is properly infinite, so $T\cG$ is purely infinite.

Finally, $T\cG$ is an open subgroupoid of
$T\cG\rtimes\Gamma$ with the same unit space.
The same bisections therefore show that every clopen subset
of its unit space is properly infinite.
Since $T\cG\rtimes\Gamma$ is effective, it is also purely infinite.

\end{proof}

\section{Kan--Thurston Theorem for ample groupoids with Cantor unit spaces}\label{sec-ample}
In this section, we establish the Kan--Thurston theorem for ample groupoids with Cantor unit spaces. Throughout this section the coefficient group is $\bZ$, with the discrete topology.
\subsection{Matui's groupoid homology for ample groupoids}

We recall the definition of Matui's groupoid homology for ample groupoids. The definition below is the constant coefficient version of Matui's definition for ample groupoids \cite[Section~3]{Matui2012}; it is also the elementary form of the \'etale groupoid homology introduced earlier by Crainic and Moerdijk \cite{CrainicMoerdijk2000,BonickeDellAieraGabeWillett2023}. 

\begin{defn}[Matui's groupoid homology]\label{def:matui-homology}
Let $\cG$ be a locally compact Hausdorff ample groupoid. The unit space is denoted by $\cG^{(0)}$, and the source and range maps are denoted by $s,r\colon \cG\to \cG^{(0)}$. For $n\geq 1$, let
$$
 \cG^{(n)}=
 \{(g_1,\ldots,g_n)\in \cG^n:s(g_i)=r(g_{i+1})\text{ for }1\leq i\leq n-1\}
$$
be the space of composable $n$-tuples of arrows. Thus $\cG^{(1)}=\cG$, while $\cG^{(0)}$ is the unit space.

For a locally compact Hausdorff space $Y$, write $C_c(Y,\bZ)$ for the abelian group of compactly supported continuous functions $Y\to\bZ$. Define the $n$-chain group of $\cG$ by
$$
 C_n(\cG)=C_c(\cG^{(n)},\bZ)\qquad(n\geq 0).
$$
Since $\bZ$ has the discrete topology, these chains are locally constant integer-valued functions with compact support. When $Y$ is compact, we simply write $C(Y,\bZ)$ instead of $C_c(Y,\bZ)$.

For $n\geq 2$, define face maps
$$
 d_i^{(n)}\colon \cG^{(n)}\to \cG^{(n-1)}\qquad(0\leq i\leq n)
$$
by
$$
 d_i^{(n)}(g_1,\ldots,g_n)=
 \begin{cases}
 (g_2,\ldots,g_n), & i=0,\\
 (g_1,\ldots,g_i g_{i+1},\ldots,g_n), & 1\leq i\leq n-1,\\
 (g_1,\ldots,g_{n-1}), & i=n.
 \end{cases}
$$
For $n=1$, set $d_0^{(1)}=s$ and $d_1^{(1)}=r$. Because $\cG$ is \'etale, these face maps are local homeomorphisms. Therefore each face map gives a push-forward homomorphism on compactly supported functions: if $p\colon Y\to Z$ is a local homeomorphism, then
$$
 p_*(f)(z)=\sum_{p(y)=z}f(y),\qquad f\in C_c(Y,\bZ).
$$
The sum is finite on compact supports.

Define $\partial_0=0$, and for $n\geq 1$ define the boundary map
$$
 \partial_n=\sum_{i=0}^n(-1)^i(d_i^{(n)})_*
 \colon C_n(\cG)\to C_{n-1}(\cG).
$$
The simplicial identities for the face maps imply $\partial_{n-1}\partial_n=0$. The groupoid homology of $\cG$, with integer coefficients, is
$$
 H_n(\cG;\bZ)=\ker(\partial_n)/\operatorname{im}(\partial_{n+1})
 \qquad(n\geq 0).
$$
\end{defn}

The degree-zero group has a useful concrete interpretation. Since
$$
 H_0(\cG;\bZ)=C_c(\cG^{(0)},\bZ)/\operatorname{im}(\partial_1),
$$
compact open subsets of the unit space define classes in $H_0(\cG)$. 

For a locally compact Hausdorff space $Y$ and a subset $U\subseteq Y$, let $1_U$ be the characteristic function on $Y$ corresponding to $U$. Then for the degree-zero groupoid homology group, we have the following fact:
\begin{prop} \label{degree-zero homology}
    If $U\subseteq\cG$ is a compact open bisection, then
$$
 [1_{s(U)}]=[1_{r(U)}]\in H_0(\cG;\bZ).
$$
\end{prop}

\begin{proof}
    Consider the characteristic function $1_U\in C_c(\cG,\mathbb{Z)}$, and apply the boundary map $\partial_1=s_*-r_*$ to $1_U$. Then we have 
    $$\partial_1(1_U)=s_*(1_U)-r_*(1_U)=1_{s(U)}-1_{r(U)},$$

where $1_{s(U)}$ and $1_{r(U)}$ lie in $C_c(\cG^{(0)},\mathbb{Z)}$. Thus, the characteristic functions of the source and range of a compact open bisection have the same homology class $[1_{s(U)}]=[1_{r(U)}]$ in $H_0(\cG;\bZ)$. 
\end{proof}

\begin{lem}\cite{Matui2016}\label{lem:kunneth}
Let $\cG$ and $ \cH$ be locally compact Hausdorff ample groupoids. Then, for every $n\geq 0$, there is a natural split short exact sequence
$$
0\longrightarrow
\bigoplus_{p+q=n} H_p(\cG;\bZ)\otimes H_q( \cH;\bZ)
\longrightarrow
H_n(\cG\times \cH;\bZ)
\longrightarrow
\bigoplus_{p+q=n-1}\operatorname{Tor}_1^{\bZ}(H_p(\cG;\bZ),H_q( \cH;\bZ))
\longrightarrow 0.
$$
Here $\cG\times \cH$ is the product groupoid, $\otimes$ is the tensor product over $\bZ$, and $\operatorname{Tor}_1^{\bZ}$ is the first Tor functor over $\bZ$. The sequence is natural, although the splitting is not natural in general.
\end{lem}

For semi-direct products, the following Lyndon-Hochschild-Serre spectral sequences exist.
\begin{thm}\label{Lyndon-Hochschild-Serre spectral sequences}
   \cite[Theorem 3.8]{Matui2012} Let $\cG$ be an ample groupoid and let $\Gamma$ be a countable discrete group. 

   Suppose that $\varphi: \Gamma \curvearrowright G$ is an action. Then there exists a spectral sequence:
$$
E_{p, q}^2=H_p\left(\Gamma; H_q(\cG; \bZ)\right) \Rightarrow H_{p+q}\left(\cG \rtimes_{\varphi} \Gamma; \bZ\right)
$$
where $H_q(G, \bZ)$ is regarded as a $\Gamma$-module via the action $\varphi$.
\end{thm}

\subsection{Cuntz algebras and their groupoid models }\label{Cuntz algebras and their groupoid models}

In this section, we introduce the graph groupoid model for the Cuntz algebra $\cO_\infty$. The Cuntz algebras $\cO_n$ and $\cO_\infty$ were introduced in \cite{Cuntz1977}. Renault gave groupoid models for $\cO_n$ \cite{Renault1980}, while Paterson's construction for non-row-finite graphs provides a model for $\cO_\infty$ \cite{Paterson2002}. We describe this model using the notation of \cite{NylandOrtega2021}.

Let $E_{\infty}$ be the directed graph with one vertex $v$ and countably many loop edges. Write $V=\{v\}$ for the vertex set and $E=\{e_i:i\in\bN\}$ for the edge set. The vertex $v$ is an infinite emitter. For each directed edge $e_i\in E$, the source and range of $e_i$ are all equal to the vertex $v$, that is $s(e_i)=r(e_i)=v$.

For the directed graph $E_{\infty}=(V,E)$,  write $E_{\infty}^*$ for the set of finite paths, including vertex $v$ as a path of length zero, and write $E_\infty^\infty$ for the set of one-sided infinite paths. For $\mu\in E_\infty^*$, let $|\mu|$ denote its length. Denote the length of $\mu \in E_\infty^\infty$ by $\infty$. Since  $v$ is an infinite emitter, the boundary path space is
\[
 X:=\partial E_{\infty}=E_{\infty}^*\sqcup E_{\infty}^\infty.
\]

For $\mu\in E_\infty^*$, define
$$
 Z(\mu)=\{\mu x:x\in X\},
$$
where $\mu x$ means concatenation of the finite path $\mu$ with the boundary path $x$. If $F\Subset E$ is finite, define the punctured cylinder
$$
 Z(\mu\setminus F)=Z(\mu)\setminus\bigcup_{e\in F}Z(\mu e).
$$
We shall use the notation $F\Subset E$ to indicate that $F$ is a finite subset of $E$. The sets $Z(\mu\setminus F)$ are compact open subsets of $X$, and they form a basis for the topology. In particular, $X$ is compact, Hausdorff and totally disconnected.

The graph groupoid $\cG_{E_\infty}$ can be defined by prefix replacement. More concretely,
$$
\cG_{E_\infty}=
\{(\mu z,|\mu|-|\omega|, \omega z) \in X \times \bZ \times X \mid \mu,\omega \in E^*_\infty ,\ z\in X\}
$$
with source $s(x,k,y)=y$, and range $r(x,k,y)=x$.

Multiplication and inverse are
$$
 (x,k,y)(y,\ell,z)=(x,k+\ell,z),\qquad (x,k,y)^{-1}=(y,-k,x).
$$
For finite paths $\mu,\omega\in E_\infty^*$ and finite $F\Subset E$, define
$$
 Z(\mu,F,\omega)=
 \{(\mu z,|\mu|-|\omega|, \omega z )\mid z\in Z(v\setminus F), v\in V\}.
$$
These sets are compact open bisections. The range and source of the above bisection are
$$
 r(Z(\mu,F,\omega))=Z(\mu\setminus F),\qquad
 s(Z(\mu,F,\omega))=Z(\omega\setminus F).
$$
The sets $Z(\mu,F,\omega)$ form a basis for an ample Hausdorff topology on $\cG_{E_\infty}$.

The associated groupoid $C^*$-algebra satisfies that  the full and reduced groupoid $C^*$-algebras coincide, and there is a canonical isomorphism
$$
 C_r^*(\cG_{E_\infty})\cong C^*(E_\infty) \cong\mathcal{O}_\infty;
$$
see \cite{Paterson2002,Raeburn2005,NylandOrtega2021}.

\subsection{Homology realization for the ample case}
In this section, we compute the  homology of $\cG_{E_\infty}$, $T\cG_{E_\infty}$, and $T\cG_{E_\infty}\rtimes\Gamma$.

We first focus on the homology of the graph groupoid $\cG_{E_\infty}$. Nyland and Ortega prove that, for every directed graph $E$, consider the graph groupoid $\cG_E$, then from \cite{NylandOrtega2021},
$$
 H_0(\cG_E;\bZ)\cong K_0(C^*(E)),\qquad
 H_1(\cG_E;\bZ)\cong K_1(C^*(E)),\qquad
 H_n(\cG_E;\bZ)=0\quad(n\geq 2).
$$
 For $E_\infty$, we have that $C^*(E_\infty)=\cO_\infty$. Therefore
$$
 H_n(\cG_{E_\infty};\bZ)\cong
 \begin{cases}
 \bZ, & n=0,\\
 0, & n\geq 1,
 \end{cases}
$$

We will also need the following explicit description of $H_0(\cG_{E_\infty};\bZ)$.

\begin{lem}\label{zero-homology of G_E_infty}
     $H_0(\cG_{E_\infty};\bZ)$ is generated by $[1_X]$, where $1_X$ is the characteristic function of the unit space $X=\cG_{E_\infty}^{(0)}$. 
\end{lem}

\begin{proof}
For each $\mu \in E^*_\infty$, the compact open bisection $Z(\mu, \emptyset,v)$ has source $X$ and range $Z(\mu)$. By Proposition \ref{degree-zero homology}, 
$$[1_{Z(\mu)}]=[1_X].$$
Hence, for every finite $F\Subset E$,
$$[1_{Z(\mu\setminus F)}]=[1_{Z(\mu)}]-\sum_{e\in F}[1_{Z(\mu e)}]=(1-|F|)[1_X].$$

Since the functions $1_{Z(\mu \setminus F)}$ generate $C(X,\bZ)$, the result follows.

\end{proof}

We next compute the homology of $T\cG_{E_\infty}$ using finite coordinate subgroupoids. Let $T$ be a countable set and let $\cG$ be an ample groupoid with compact unit space $Y=\cG^{(0)}$. We first focus on the relationship between the algebraic structure and the homology of finite-support product groupoid $T\cG$. 

For simplicity, we use $Y^T$ for $\Pi_T Y$ corresponding to the product space of all functions from $T$ to $Y$, with the product topology. For a finite subset $J\Subset T$, define
$$
 \cG_J=\{f\in T\cG\mid f(t)\in Y\text{ for all }t\notin J\}.
$$
Then
$$
 \cG_J\cong \cG^J\times Y^{T\setminus J},
$$
where $\cG^J$ is the finite product of copies of $\cG$ indexed by $J$, and $Y^{T\setminus J}$ is viewed as a unit groupoid. The unit space of $\cG_J$ is still $Y^T=Y^J\times Y^{T\setminus J}$. 

These form a directed family of open subgroupoids of $T\cG$, and 
$$T\cG=\bigcup_{J\Subset T}\cG_J.$$

\begin{lem}\label{lem:filtered-colimit}
For every $n\geq 0$,
$$
 C_n(T\cG;\bZ)=\varinjlim_{J\Subset T} C_n(\cG_J;\bZ).
$$
Consequently,
$$
 H_n(T\cG;\bZ)=\varinjlim_{J\Subset T} H_n(\cG_J;\bZ).
$$
\end{lem}

\begin{proof}
The inclusions $\cG_J\subseteq\cG_{J'}$, for
$J\subseteq J'$, induce chain maps by extension by zero.
For each $n\geqslant 0$, the spaces $\cG_J^{(n)}$ form
a directed open cover of $(T\cG)^{(n)}$.
Every compact subset is therefore contained in some
$\cG_J^{(n)}$. In particular, every compactly supported
$n$-chain on $T\cG$ comes from a finite stage.

Since these maps commute with the boundary maps, we obtain
an isomorphism of chain complexes
\[
C_\bullet(T\cG;\bZ)
\cong
\varinjlim_{J\Subset T}
C_\bullet(\cG_J;\bZ).
\]
Filtered colimits of abelian groups are exact and hence commute
with homology. Thus
\[
H_n(T\cG;\bZ)
\cong
\varinjlim_{J\Subset T}
H_n(\cG_J;\bZ)
\]
for every $n\geq 0$.

\end{proof}

We now specialize to $\cG=\cG_{E_\infty}$ and $X=\partial E_\infty$.

\begin{lem}\label{homology of G^J}
    For every finite subset $J\Subset T$, 
    $$
 H_n(\cG_{E_\infty}^{J};\bZ)\cong
 \begin{cases}
 \bZ, & n=0,\\
 0, & n\geq 1.
 \end{cases}
$$

And $[1_{X^J}]$ is the generator of the degree-zero homology.
\end{lem}
\begin{proof}
    The computation of $H_*(\cG_{E_\infty})$ preceding Lemma \ref{zero-homology of G_E_infty} and the K\"unneth formula for groupoid homology, stated as Lemma~\ref{lem:kunneth}, by induction on $|J|$, implies that
$$
 H_n(\cG_{E_\infty}^J;\bZ)\cong
 \begin{cases}
 \bZ, & n=0,\\
 0, & n\geq 1.
 \end{cases}
$$
Here no Tor terms occur, because the only nonzero homology group involved is the group $\bZ$ in degree zero. 

Using the same method as in Lemma \ref{zero-homology of G_E_infty}, one can show that $[1_{X^J}]$ is also the generator of $H_0(\cG_{E_\infty}^J;\bZ)$.
\end{proof}

\begin{lem}\label{lem:finite-homology}
For every finite subset $J\Subset T$,
$$
 H_n((\cG_{E_\infty})_J;\bZ)\cong
 \begin{cases}
 C(X^{T\setminus J},\bZ), & n=0,\\
 0, & n\geq 1.
 \end{cases}
$$
\end{lem}

\begin{proof}
By the finite-coordinate identification above,
$$
 (\cG_{E_\infty})_J\cong \cG_{E_\infty}^J\times X^{T\setminus J},
$$
with $X^{T\setminus J}$ regarded as a unit groupoid. The unit groupoid on a compact totally disconnected space $Y$ has
$$
 H_0(Y;\bZ)=C(Y,\bZ),\qquad H_n(Y;\bZ)=0\quad(n\geq 1).
$$
Moreover, by Lemma \ref{homology of G^J}
$$
 H_n(\cG_{E_\infty}^J;\bZ)\cong
 \begin{cases}
 \bZ, & n=0,\\
 0, & n\geq 1.
 \end{cases}
$$
 Applying the K\"unneth formula once more to
$\cG_{E_\infty}^J\times X^{T\setminus J}$ gives the desired result.
\end{proof}

\begin{thm}\label{thm:homology of TG}
Let $T$ be any countable set. Then
$$
 H_n(T \cG_{E_\infty};\bZ)\cong
 \begin{cases}
 \bZ, & n=0,\\
 0, & n\geq 1.
 \end{cases}
$$
Under this isomorphism, the class $[1_{X^T}]$ is the generator of $H_0(T \cG_{E_\infty})$.
\end{thm}

\begin{proof}
Write $\cG=\cG_{E_\infty}$ and $X=\cG^{(0)}$.
By Lemmas~\ref{lem:filtered-colimit}
and~\ref{lem:finite-homology},
\[
 H_n(T\cG;\bZ)
 \cong \varinjlim_{J\Subset T}H_n(\cG_J;\bZ)
 =0
 \qquad(n\geq1),
\]
where
\[
 \cG_J\cong\cG^J\times X^{T\setminus J}.
\]
It remains to prove that $H_0(T\cG;\bZ)$ is infinite
cyclic, generated by $[1_{X^T}]$.

Let
\[
 R=\mathcal O(\vec\mu,\vec F;t_1,\ldots,t_k)
\]
be a basic clopen cylinder of $(T\cG)^{(0)}=X^T$, where the $t_i$ are distinct, $\vec{\mu}=(\mu_1,\dots,\mu_k)$, $\vec{F}:=(F_1,\dots,F_k)$ such that $\mu_i\in E_\infty^*$, and $F_i\Subset E$ ($F_i$ could be empty), with $E$ the edge set of $E_\infty$.

For any tuple of finite words $\vec\omega=(\omega_1,\dots,\omega_k)$, the compact open
bisection
\[
 \mathcal O(\vec\omega,\vec\varnothing,\vec v;t_1,\ldots,t_k)
\]
has source $X^T$ and range
$\mathcal O(\vec\omega,\vec\varnothing;t_1,\ldots,t_k)$.
Here $\vec v=(v,\ldots,v)$, where $v$ is the unique vertex representing the empty word,
and $\vec\varnothing=(\varnothing,\ldots,\varnothing)$.
Proposition~\ref{degree-zero homology} gives
\[
 [1_{\mathcal O(\vec\omega,\vec\varnothing;t_1,\ldots,t_k)}]
 =[1_{X^T}].
\]

For each coordinate, the disjoint decomposition
\[
 Z(\mu_i)
 =
 Z(\mu_i\setminus F_i)
 \sqcup
 \bigsqcup_{e\in F_i}Z(\mu_i e)
\]
gives
\[
 1_R(x)
 =
 \prod_{i=1}^k
 \left(
  1_{Z(\mu_i)}(x_{t_i})
  -
  \sum_{e\in F_i}1_{Z(\mu_i e)}(x_{t_i})
 \right).
\]
Expanding this product gives a signed sum of cylinder
indicators with no excluded edges.
Each has the homology class $[1_{X^T}]$.
Thus, including when some $F_i$ are empty,
\[
 [1_R]
 =
 \left(\prod_{i=1}^k(1-|F_i|)\right)[1_{X^T}]
 \quad\text{in }H_0(T\cG;\bZ).
\]

The basic cylinders are closed under finite intersections,
up to the empty set.
By compactness, their characteristic functions generate $C(X^T,\bZ)$.
Thus, the formula therefore shows that $[1_{X^T}]$ generates $H_0(T\cG;\bZ)$.

Finally, suppose $m\cdot[1_{X^T}]=0$ for some $m\in\bZ$.
Choose $\phi\in C_c(T\cG,\bZ)$ with
$\partial_1\phi=m \cdot 1_{X^T}$.
By the compact-support argument in
Lemma~\ref{lem:filtered-colimit}, $\phi$ is supported in
$\cG_J$ for some finite $J\Subset T$.
Enlarging $J$ if necessary, we may assume that $J$ is nonempty.

Fix $y\in X^{T\setminus J}$ and define
\[
 \phi_y(g)=\phi(g,y)
 \qquad(g\in\cG^J).
\]
Then $\phi_y$ is a continuous map from $\cG^J$ to $\bZ$, and $\phi_y$ is compactly supported: its support is contained in the compact projection of
$ {supp}(\phi)$ onto $\cG^J$.
Since source and range leave the $y$-coordinate unchanged,
\[
 (\partial_1\phi_y)(x)
 =
 (\partial_1\phi)(x,y)
 =
 m \cdot 1_{X^J}(x).
\]
Hence $m\cdot[1_{X^J}]=0$ in $H_0(\cG^J;\bZ)$,
so $m=0$ by Lemma~\ref{homology of G^J}.

Consequently,
\[
 H_0(T\cG;\bZ)=\bZ[1_{X^T}],
\]
as required.
\end{proof}

\begin{thm}\label{thm: homology of TG_Gamma}
        Let $\Gamma$ be a countable discrete group acting on a countable set $T$. Then the groupoid homology of the twisted topological groupoid $T\cG_{E_\infty}\rtimes\Gamma$ is equal to the group homology of $\Gamma$
        $$H_n(T\cG_{E_\infty}\rtimes\Gamma;\bZ)\cong H_n(\Gamma;\bZ).$$
\end{thm}
\begin{proof}
By Theorem \ref{thm:homology of TG}, we know that the only non-trivial homology of $T\cG_{E_\infty}$ is in degree-zero which is isomorphic to $\bZ$. Every coordinate permutation preserves the constant function $1_{(T\cG)^{(0)}}$ and hence fixes its homology class. Since the class generates $H_0(T\cG_{E_\infty};\bZ)$, the induced $\Gamma$-action on $H_0(T\cG_{E_\infty};\bZ)$ is trivial.  Using the Lyndon--Hochschild--Serre spectral sequences in Theorem \ref{Lyndon-Hochschild-Serre spectral sequences}, we have 
    $$E_{p, q}^2=H_p\left(\Gamma; H_q(T\cG_{E_\infty}; \bZ)\right) \Rightarrow H_{p+q}\left(T\cG_{E_\infty} \rtimes \Gamma; \bZ\right).$$
It collapses at the $E^2$-page, with only one nonzero
filtration quotient in each total degree. Thus
$$H_n(T\cG_{E_\infty}\rtimes\Gamma;\bZ)\cong H_n(\Gamma;\bZ).$$
\end{proof}

\begin{cor}\label{cor:ample-KT}
Let $Y$ be a path-connected countable CW complex.  Then there is an effective minimal ample purely infinite groupoid $\cG_Y^{\mathrm{amp}}$ with Cantor unit space such that
\[
 H_n(\cG_Y^{\mathrm{amp}};\bZ)\cong H_n(Y;\bZ)
\]
for every $n\geq 0$.
\end{cor}
\begin{proof}
Choose a countable group $\Gamma_Y$ as in Theorem~\ref{thm:classical-KT}, let $T=\Gamma_Y$, and let $\Gamma_Y$ act on $T$ by left multiplication.  Set
\[
 \cG_Y^{\mathrm{amp}}:=\Gamma_Y \cG_{E_\infty}\rtimes\Gamma_Y.
\]
The graph groupoid $\cG_{E_\infty}$ is minimal: from the prefix-replacement description in Section~\ref{Cuntz algebras and their groupoid models}, the orbit of any boundary path meets every nonempty cylinder.  It is also effective, since every cylinder contains a non-eventually-periodic infinite path and hence units with trivial isotropy are dense.  Its compact unit space has no isolated points and is totally disconnected, so it is a Cantor set.

The left multiplication action is free.  Propositions \ref{from G to TGxGamma} and~\ref{from G to TG} therefore imply that $\cG_Y^{\mathrm{amp}}$ is ample, minimal and effective, and its unit space is the Cantor space $(\cG_{E_\infty}^{(0)})^T$. From the description of the topological basis of $\cG_{E_\infty}$ in Section~\ref{Cuntz algebras and their groupoid models}, it is easy to see that $\cG_{E_\infty}$ is purely infinite. Then by Proposition \ref{GT purely infinite}, $\cG_Y^{\mathrm{amp}}$ is purely infinite. Finally, Theorems \ref{thm: homology of TG_Gamma} and \ref{thm:classical-KT} give
\[
 H_n(\cG_Y^{\mathrm{amp}};\bZ)
 \cong H_n(\Gamma_Y;\bZ)
 \cong H_n(Y;\bZ)
\]
for all $n\geq 0$.
\end{proof}

\section{Kan--Thurston Theorem for \'etale groupoids with connected unit spaces}\label{sec:connected-unit-space}
In this section, we establish the Kan--Thurston theorem for \'etale groupoids with connected unit spaces. To obtain connected unit spaces, we replace $\cG_{E_\infty}$ by the groupoid model for the Jiang--Su algebra \cite{JiangSu1999}  of Deeley, Putnam and Strung \cite{DeeleyPutnamStrung2018}.
Let $(Z,\zeta)$ be the dynamical system used in their construction, where
$\zeta\colon Z\to Z$ is a minimal, uniquely ergodic homeomorphism.
The space $Z$ is compact, connected, and metrizable, has finite covering
dimension, and contains at least two points. Its integral \v{C}ech cohomology
agrees with that of a point.

Fix $z_0\in Z$ and let
\[
R_\zeta
=
\{(x,\zeta^n(x)):x\in Z,\ n\in\bZ\},
\]
with the topology induced by the transformation groupoid
$Z\rtimes_\zeta\bZ$.
Let $\cH:=R_{z_0}\subseteq R_\zeta$ be the open
subgroupoid obtained by splitting the orbit of $z_0$ into
\[
\{\zeta^n(z_0):n\geqslant 0\}
\quad\text{and}\quad
\{\zeta^n(z_0):n<0\},
\]
while leaving all other orbits unchanged.
Then $\cH$ is a principal minimal \'etale groupoid
with unit space $Z$, and the construction in \cite{DeeleyPutnamStrung2018}
gives
\[
C^*(\cH)\cong\mathcal{Z},
\]
where $\mathcal{Z}$ denotes the Jiang--Su algebra.

For general \'etale groupoids,  the complex of compactly supported integer-valued functions need not compute Crainic--Moerdijk homology. We therefore use an equivariant c-soft resolution of the constant sheaf. Let us now recall the Crainic--Moerdijk homology for general \'etale groupoids.

\subsection{Crainic--Moerdijk homology for \'etale groupoids} We use Crainic--Moerdijk (CM) homology  with coefficients in the constant sheaf $\underline{\bZ}$ \cite{CrainicMoerdijk2000}, in generality developed by Deeley and Willett \cite[Appendix~A]{DeeleyWillett2025}. Throughout this section, all groupoids are locally compact, Hausdorff, second countable, and \'etale. 

Let $\cK$ be such a groupoid, with unit space $W=\cK^{(0)}$. Choose an equivariant c-soft resolution of the constant coefficient sheaf $\underline{\bZ}_W$,
\begin{equation}\label{eq:cm-resolution}
0\longrightarrow\underline{\bZ}_W
\xrightarrow{\iota}\cS^0\xrightarrow{d}\cS^1\xrightarrow{d}\cdots.
\end{equation}
Here $c$-soft means that sections over compact subsets of $W$ extend globally.

For $p\geq1$, let $\tau_p:\cK^{(p)}\to W$ be the map sending $(k_1,\ldots,k_p)$ to $r(k_1)$, and let $\tau_0=\mathrm{id}_W$. Let
$$
B_p^j={Sec}_c(\cK^{(p)};\tau_p^{-1}\cS^j),
\qquad p,j\geq0.
$$
  We use $ {Sec}$ and $ {Sec}_c$ for sections and compactly supported sections, respectively.

The horizontal differential is
\[
\partial=\sum_{i=0}^{p}(-1)^i(d_i)_*:
B_p^j\longrightarrow B_{p-1}^j
\qquad (p\geq 1),
\]
with $\partial=0$ for $p=0$.
Here $(d_i)_*$ is defined by summing over the fibres of
the face map $d_i$, with coefficient transport:
for the zeroth face, a value in $S^j_{r(k_1)}$ is
transported to $S^j_{s(k_1)}$ by the action of $k_1^{-1}$;
for all other faces, the coefficient is unchanged. The vertical differential $d:B_p^j\to B_p^{j+1}$ comes from \eqref{eq:cm-resolution}. Define
\begin{equation}
C_n^{\mathrm{CM}}(\cK;\underline{\bZ})
=\bigoplus_{\substack{p,j\geq0\\p-j=n}}B_p^j,
\qquad D|_{B_p^j}=\partial+(-1)^p d,
\end{equation}
and set
$$
H_n^{\mathrm{CM}}(\cK;\underline{\bZ})
=H_n\bigl(C_\bullet^{\mathrm{CM}}(\cK;\underline{\bZ})\bigr)
\qquad(n\in\bZ).
$$

By \cite[Appendix~A]{DeeleyWillett2025}, the homology is independent of the choice of resolution. Hence it is well-defined, and we simplify this by $H_n(\cK;\underline{\bZ})$. If $W$ is compact, the constant section $1_W$ determines the cycle $\iota(1_W)$ in bidegree $(0,0)$ and hence the unit class $[1_W]\in H_0(\cK;\underline{\bZ}).$

Viewing a compact metrizable space as a unit groupoid, we have the following identification between the CM homology of the unit groupoid and the \v{C}ech cohomology of the space:

\begin{lem}\cite[Example~1.8]{DeeleyWillett2025}\label{lem:cm-unit-integral}
For a compact metric space $Y$ regarded as a unit groupoid,
\begin{equation}
H_n(Y;\underline{\bZ})
\cong\check H^{-n}(Y;\bZ)\qquad(n\in\bZ),
\end{equation}
where $\check H^*$ is the \v{C}ech cohomology, which vanishes in all negative degrees.
\end{lem}

 Applying the K\"unneth theorem \cite[Theorem~3.1]{ProiettiYamashita2025} to integral CM homology, we have the following Lemma:

\begin{lem}\label{lem:cm-finite-product-integral}
Let $\cK$ and $\cL$ be \'etale groupoids with compact metrizable unit spaces of finite covering dimension. Suppose their integral CM homology vanishes in every degree other than zero and is equal to $\bZ\cdot[1_{\cK^{(0)}}]$ and $\bZ\cdot[1_{\cL^{(0)}}]$ in degree zero. Then
$$
H_n(\cK\times\cL;\underline{\bZ})=
\begin{cases}\bZ\cdot[1_{\cK^{(0)}\times\cL^{(0)}}],&n=0,\\0,&n\neq0.\end{cases}
$$

\end{lem}

\begin{lem}\label{lem:cm-compact-factor-integral}
Let $K$ be an étale groupoid with compact metrizable unit space $W$, and let
$Y$ be an integrally \v{C}ech-acyclic compact metrizable space, regarded as a
unit groupoid. The projection $\pi\colon K\times Y\to K$ induces isomorphisms
\[
  \pi^*\colon H_n(K;\underline{\bZ})
  \xrightarrow{\cong} H_n(K\times Y;\underline{\bZ})
  \qquad (n\in \bZ).
\]
In degree zero, $\pi^*$ sends $[1_W]$ to $[1_{W\times Y}]$.

\end{lem}
\begin{proof}
Let $\pi_p:\cK^{(p)}\times Y\to\cK^{(p)}$ be the projection. Each $\pi_p$ is proper because $Y$ is compact. Choose an equivariant resolution $\mathcal I^\bullet$ of $\underline{\bZ}_{W\times Y}$ whose terms are also injective as ordinary sheaves \cite[Lemma~A.3]{DeeleyWillett2025}.

Since $\pi_0:W\times Y\to W$ is defined on the unit space, it induces $\pi_*$ on the resolution $\mathcal I^\bullet$. For an open subset $U\subseteq W$, the ordinary direct image is
\[
(\pi_{0*}\mathcal I^j)(U)= {Sec}(U\times Y;\mathcal I^j).
\]
We claim that pulling back integer-valued locally constant functions gives a resolution of $\underline{\bZ}_W$
\begin{equation}\label{eq:pushforward-resolution}
0\longrightarrow\underline{\bZ}_W
\longrightarrow\pi_{0*}\mathcal I^0
\longrightarrow\pi_{0*}\mathcal I^1\longrightarrow\cdots.
\end{equation}
To check exactness, take germs at $w\in W$ and take the stalk of this sequence, we get the stalk complex $(\pi_{0*}\mathcal I^\bullet)_w$. It suffices to check the exactness of $(\pi_{0*}\mathcal I^\bullet)_w$ for $w \in W$. Using \cite[Theorem~III.6.2]{Iversen1986}, we can identify the homology of $(\pi_{0*}\mathcal I^\bullet)_w$ with the sheaf cohomology of the fibers $Y$, which equals the \v{C}ech cohomology:
$$H^j\bigl((\pi_{0*}\mathcal I^\bullet)_w\bigr) \cong H^j(Y;\underline{\bZ}_Y).$$

For compact metric spaces, the sheaf cohomology $H^j(Y;\underline{\bZ}_Y)$ agrees with the \v{C}ech cohomology $\check H^j(Y;\bZ)$ \cite[Chapter~III, Section~4]{Bredon1997}. Hence, $H^j\bigl((\pi_{0*}\mathcal I^\bullet)_w\bigr) \cong\check H^j(Y;\bZ)$. By the \v{C}ech-acyclicity of $Y$, we obtain the exactness of (\ref{eq:pushforward-resolution}). Its terms inherit the $\cK$-action. They are injective as ordinary sheaves, since $\pi_{0*}$ is right adjoint to the exact inverse-image functor, and hence are c-soft.

Let $\tau_p$ and $\tau'_p$ be the range maps on the nerves of $\cK$ and $\cK\times Y$. Since $\tau_p$ is a local homeomorphism, the inverse image commutes with this direct image. Properness of $\pi_p$ then gives
\begin{equation}\label{eq:jiang-su-product-complex}
 {Sec}_c(\cK^{(p)};\tau_p^{-1}\pi_{0*}\mathcal I^j)
\cong
 {Sec}_c(\cK^{(p)}\times Y;(\tau'_p)^{-1}\mathcal I^j).
\end{equation}
These identifications commute with both differentials: the face maps change only the $\cK$-coordinate. They identify the integral CM complexes and preserve the constant unit cycle, thereby proving the lemma.
\end{proof}

\begin{lem}\label{lem:cm-open-union-integral}
Suppose $\cK=\bigcup_i\cK_i$ is a directed union of open subgroupoids with the same compact metric unit space $W$. Extension by zero induces
$$
H_n(\cK;\underline{\bZ})
\cong\varinjlim_i H_n(\cK_i;\underline{\bZ})
\qquad(n\in\bZ).
$$
Every inclusion sends the unit class $[1_W]$ to the unit class $[1_W]$.
\end{lem}
\begin{proof}
Choose one $\cK$-equivariant $c$-soft resolution of $\underline{\bZ}_W$ and restrict its action to each subgroupoid. The spaces $\cK_i^{(p)}$ form a directed open cover of $\cK^{(p)}$, so every compact support is contained in one stage. Hence
\[
 {Sec}_c(\cK^{(p)};\tau_p^{-1}\cS^j)
=\varinjlim_i {Sec}_c(\cK_i^{(p)};\tau_p^{-1}\cS^j).
\]
Extension by zero commutes with both differentials. Direct sums commute with filtered colimits, and filtered colimits of abelian groups are exact; taking homology gives the assertion. On the common unit space, each inclusion fixes the cycle $\iota(1_W)$.
\end{proof}

\subsection{Homology realization for \'etale groupoids with connected unit spaces}

Using the results in \cite{DeeleyWillett2025}, we have the following results:

\begin{prop}\cite{DeeleyWillett2025}\label{prop:jiang-su-homology}
For the groupoid model $ \cH$ for Jiang--Su algebra,
$$
 H_n( \cH;\underline{\bZ})\cong
 \begin{cases}
 \bZ, & n=0,\\
 0, & n\neq 0.
 \end{cases}
$$
Under this isomorphism, the class $[1_Z]$ is the generator of $H_0( \cH)$.
\end{prop}

Let $T$ be a countable set. For finite set $J\Subset T$, define
\begin{equation}\label{eq:jiang-su-finite-stage}
\cH_J=\{h\in T\cH:h(t)\in Z\text{ for every }t\notin J\}
\cong\cH^J\times Z^{T\setminus J}.
\end{equation}
Here $\cH^J=\prod_{t\in J}\cH$ is a finite product of groupoids, and the tail $Z^{T\setminus J}$ is a unit groupoid. Outside $J$, each coordinate is an identity arrow at an arbitrary point of $Z$, so every stage has unit space $Z^T$. Each $\cH_J$ is open in $T\cH$ by Definition~\ref{defn:groupoid-svg}.

\begin{prop}\label{lem:finite-homology-jiang-su}
For every finite subset $J\Subset T$ and every $n\in\bZ$,
\begin{equation}\label{eq:cm-finite-stage-homology}
H_n(\cH_J;\underline{\bZ})=
\begin{cases}\bZ\cdot[1_{Z^T}],&n=0,\\0,&n\neq0.\end{cases}
\end{equation}
For $J\subseteq J'$, inclusion induces the identity on $\bZ$ when both degree-zero groups are identified by their unit generators.
\end{prop}
\begin{proof}
First apply Lemma~\ref{lem:cm-finite-product-integral} to Proposition~\ref{prop:jiang-su-homology}. Its dimension hypothesis holds because $Z$ has finite covering dimension. This gives
\begin{equation}\label{eq:jiang-su-finite-product}
H_n(\cH^J;\underline{\bZ})=
\begin{cases}\bZ\cdot[1_{Z^J}],&n=0,\\0,&n\neq0.\end{cases}
\end{equation}

Next consider the tail $Y_J=Z^{T\setminus J}$. Lemmas~\ref{lem:cm-unit-integral} and~\ref{lem:cm-finite-product-integral}, applied to the unit groupoid $Z$, show that every finite power $Z^F$ is integrally \v{C}ech-acyclic. The tail is the inverse limit of these finite powers, with coordinate projections as bonding maps. Continuity of \v{C}ech cohomology gives
\[
\check H^j(Y_J;\bZ)
\cong\varinjlim_{F\Subset T\setminus J}\check H^j(Z^F;\bZ)
=\begin{cases}\bZ\cdot1_{Y_J},&j=0,\\0,&j>0.\end{cases}
\]
Indeed, the induced maps on degree-zero cohomology preserve the constant function $1$.

Then Lemma~\ref{lem:cm-compact-factor-integral} gives unit-preserving isomorphisms
$$
H_n(\cH_J;\underline{\bZ})
\cong H_n(\cH^J;\underline{\bZ}).
$$
Together with \eqref{eq:jiang-su-finite-product}, this proves \eqref{eq:cm-finite-stage-homology}. No dimension bound on the tail is needed.

Finally, extension by zero along $\cH_J\hookrightarrow\cH_{J'}$ fixes the unit class, as in Lemma~\ref{lem:cm-open-union-integral}. Since this class generates both degree-zero groups, the connecting map is the identity on the identified copies of $\bZ$.
\end{proof}

The finite-coordinate stages form a directed open cover
\[
T\cH=\bigcup_{J\Subset T}\cH_J.
\]
Every stage is locally compact, Hausdorff and second countable, the inclusions are open, and any two stages lie in a common larger stage. Since there are countably many stages, their union has these properties as well. Its unit space is the compact connected metric space $Z^T$.

\begin{thm}\label{thm:T-jiang-su-homology}
For the groupoid model $ \cH$ for Jiang--Su algebra and every countable set $T$,
\begin{equation}\label{eq:cm-restricted-product-homology}
H_n(T\cH;\underline{\bZ})=
\begin{cases}\bZ\cdot[1_{Z^T}],&n=0,\\0,&n\neq0.\end{cases}
\end{equation}
Every finite-stage inclusion induces an isomorphism on integral CM homology in every integer degree.
\end{thm}
\begin{proof}
Lemma~\ref{lem:cm-open-union-integral} gives
\[
H_n(T\cH;\underline{\bZ})
\cong\varinjlim_{J\Subset T}H_n(\cH_J;\underline{\bZ}).
\]
By Proposition~\ref{lem:finite-homology-jiang-su}, all terms vanish when $n\neq0$. In degree zero, this is the constant system $\bZ$ with identity connecting maps, and the unit class gives its generator at every stage and in the colimit.
\end{proof}

Let a countable discrete group $\Gamma$ act on $T$. It acts on $T\cH$ by coordinate permutations,
\[
(\gamma\cdot h)(t)=h(\gamma^{-1}t),
\]
as in Section~2. This action fixes the constant unit section $1_{Z^T}$.

\begin{thm}\label{thm: homology of jiangsu TH_Gamma J}
Let $\Gamma$ be a countable group acting on a countable set $T$, and let $ \cH$ be the groupoid model for Jiang--Su algebra,
\[
H_n(T\cH\rtimes\Gamma;\underline{\bZ})
\cong H_n(\Gamma;\bZ)\qquad(n\in\bZ).
\]
where $H_n(\Gamma;\bZ)=0$ for $n<0$.
\end{thm}

\begin{rem}
    In the proof of Theorem~\ref{thm: homology of TG_Gamma}, we used Matui's spectral sequence for the homology
of an ample groupoid. Here the unit space $Z^T$ may be
infinite-dimensional, so Crainic--Moerdijk's spectral sequence \cite{CrainicMoerdijk2000}, which
requires a dimension hypothesis, is unavailable in our setting.
We therefore first show that the direct-sum bar total complex
computes the Crainic--Moerdijk homology of the semidirect product.
Once this comparison is established, the homology can be calculated easily.
\end{rem}

\begin{proof}[Proof of Theorem \ref{thm: homology of jiangsu TH_Gamma J}]

Let $W=Z^T$ and $\cG=T\cH\rtimes\Gamma$.
Following Crainic and Moerdijk's proof of the Leray--Hochschild--Serre spectral sequence \cite{CrainicMoerdijk2000}, consider the comma groupoid
$\cL=*/\pi$ of the projection $\pi\colon\cG\to\Gamma$. Here $*$ denotes the unique object of $\Gamma$, viewed as a groupoid.
The unit and arrow spaces of $\cL$ are $W\times\Gamma$ and $\cG\times\Gamma$, respectively, with the product topologies. An arrow has the form $(f,\gamma;\alpha)$ with source $(\gamma^{-1}\cdot s(f),\alpha)$ and range $(r(f),\gamma\alpha)$. Let $\rho\colon\cL\to\cG$ be the projection $\rho(f,\gamma;\alpha)=(f,\gamma)$. Each $\lambda\in\Gamma$ acts on $\cL$ by $\lambda\cdot(f,\gamma;\alpha)=(f,\gamma;\alpha\lambda^{-1})$. 

Choose a $\cG$-equivariant c-soft resolution $\underline{\bZ}_W\xrightarrow{\iota}S^\bullet$. Use its restriction on $T\cH$ and
its pullback along $\rho$ on $\cL$. 

Define a $\Gamma$-equivariant homomorphism $F\colon\cL\to T\cH$ by $F(f,\gamma;\alpha)=(\gamma\alpha)^{-1}\cdot f$,  and define a section $i\colon T\cH \to\cL$ by $i(f)=(f,1_\Gamma;1_\Gamma)$. By the defining formulas, we have $F\circ i=\mathrm{id}_{T\cH}$. For $(w,\alpha)\in \cL^{(0)}$, $i\circ F(w,\alpha)=(\alpha^{-1} w,1_\Gamma)$. $i\circ F(w,\alpha)\neq (w,\alpha)$, unless $\alpha=1_\Gamma$. So for every $(w,\alpha)\in \cL^{(0)}$, we consider the arrow $\theta_{(w,\alpha)}=(1_{\alpha^{-1}\cdot w},\alpha^{-1};\alpha) $ in $\cL$. The arrow $\theta_{(w,\alpha)}$ has source $(w,\alpha)$ and range $(\alpha^{-1} w,1_\Gamma)=i\circ F(w,\alpha)$. From the multiplication formula, we have that
\[
\theta_{r(h)} h=(i( F(h))\theta_{s(h)} \text{, for } h\in \cL. 
\]
The map $(w,\alpha)\mapsto\theta_{(w,\alpha)}$ is continuous on each open subset $W\times\{\alpha\}$. Thus $\theta$ is a continuous natural isomorphism from $\mathrm{id}_{\cL}$ to $i\circ F$.

On units, $F$ is given by $F^{(0)}(w,\alpha)=\alpha^{-1}\cdot w$.
For each $\alpha\in\Gamma$, this map restricts to a homeomorphism
from the open subset $W\times\{\alpha\}$ onto $W$. Thus $F$ is \'etale. In each degree $j$,
transport along $\rho(\theta_{(w,\alpha)})$ identifies the stalk $S^j_w$ with $S^j_{\alpha^{-1}\cdot w}$. By naturality of $\theta$, these maps give an isomorphism $\rho^*S^\bullet\cong F^*(S^\bullet|_{T\cH})$. With this
identification, summation along the fibres of $F^{(p)}$ gives
a chain map $F_*$ by \cite[\S~3.7(2)]{CrainicMoerdijk2000}. To see that $F_*$ is $\Gamma$-equivariant, let $\lambda\in\Gamma$. Since $\rho(w,\alpha)=\rho(w,\alpha\lambda^{-1})=w$, the induced action of $\lambda$ on $\rho^*S^j$ sends $a\in S^j_w$ at $(w,\alpha)$ to the same element at $(w,\alpha\lambda^{-1})$. On $T\cH$, $\lambda$ sends
$S^j_{\alpha^{-1}\cdot w}$ to $S^j_{\lambda\cdot (\alpha^{-1}\cdot w)}$ by transport along
$(1_{\lambda\cdot (\alpha^{-1}\cdot w)},\lambda)$. Since
\[
  \rho(\theta_{\lambda (w,\alpha)})
  =(1_{\lambda\cdot (\alpha^{-1}\cdot w)},\lambda)\,\rho(\theta_{(w,\alpha)}),
\]
the two orders of transport agree. As $F$ is $\Gamma$-equivariant,
summing over the fibres gives $F_*(\lambda c)=\lambda F_*(c)$.

Extension by zero along $i^{(p)}$ defines $i_*$. Since $F\circ i=\mathrm{id}_{T\cH}$, we have $F_*i_*=\mathrm{id}$.
The natural isomorphism $\theta$ gives a chain homotopy in each resolution degree by the construction in the proof of Proposition 3.8 \cite{CrainicMoerdijk2000}. These homotopies commute with the resolution differential, so $i_*F_*\simeq\mathrm{id}$ on $C_\bullet (\cL; \underline{\bZ})$.

Let $\bZ[0]$ denote the chain complex consisting of
$\bZ$ in degree zero and zero in every other degree, with trivial $\Gamma$-action. $\iota(1_W)$ is a $\Gamma$-fixed cycle, so the assignment
\[
 \eta\colon\bZ[0]\longrightarrow C_\bullet (T\cH; \underline{\bZ}),
 \qquad \eta(1)=\iota(1_W),
\]
defines a $\Gamma$-equivariant chain map. By Theorem~\ref{thm:T-jiang-su-homology}, $[\iota(1_W)]$ generates $H_0(T\cH;\underline{\bZ})\cong\bZ$ and the homology vanishes in every other degree. Thus $\eta$ is a quasi-isomorphism.

For $p\geq 1$, let $(g_1,\ldots,g_p)\in\cG^{(p)}$ and write
$g_k=(f_k,\gamma_k)$. By the source and range formulas for $\cL$,
the arrows $(f_k,\gamma_k;\alpha_k)$ form a composable tuple
if and only if $\alpha_{k-1}=\gamma_k\alpha_k $, for $ 2\leq k\leq p$.
Thus each choice of $\alpha_p\in\Gamma$ determines a unique lift
of $(g_1,\ldots,g_p)$ to $\cL^{(p)}$. Sending this lift to
$(\alpha_p^{-1},(g_1,\ldots,g_p))$ gives a homeomorphism
$\cL^{(p)}\cong\Gamma\times\cG^{(p)}$, since the inverse is
given by the above recursion and $\Gamma$ is discrete.
For $p=0$, the homeomorphism is $(w,\alpha)\mapsto(\alpha^{-1},w)$.
In every degree, $\Gamma$ acts by left translation on the first
factor, since $(\alpha\lambda^{-1})^{-1}=\lambda\alpha^{-1}$. Thus in each bidegree
\[
 B_p^j(\cL)\cong\bZ\Gamma\otimes_{\bZ}B_p^j(\cG).
\]
Under this identification, the map induced by $\rho$ sends
$\gamma\otimes b$ to $b$ for every $\gamma\in\Gamma$ and
$b\in B_p^j(\cG)$. Viewing $\bZ$ as the trivial right
$\bZ\Gamma$-module, we obtain an isomorphism of chain complexes
\[  \bZ\otimes_{\bZ\Gamma}C_\bullet(\cL;\underline{\bZ})
  \xrightarrow{\cong} C_\bullet(\cG;\underline{\bZ}).
\]
In bidegree $(p,j)$, its inverse sends $b$ to
$1\otimes(1_\Gamma\otimes b)$.

Let $P_\bullet\to\bZ$ be the homogeneous right bar resolution
of $\Gamma$. Its augmentation induces
\[
 \operatorname{Tot}^{\oplus}
     (P_\bullet\otimes_{\bZ\Gamma}C_\bullet (\cL; \underline{\bZ}))
 \longrightarrow C_\bullet (\cG;\underline{\bZ}).
\]
To see that this is a quasi-isomorphism, put the target in bar degree
$-1$ and filter the augmented total complex by nerve degree $p$.
In each successive quotient the augmented bar row is
$P_\bullet\otimes_{\bZ}B_p^j(\cG)\to B_p^j(\cG)$.
As in the proof of Theorem 4.4 in \cite{CrainicMoerdijk2000}, inserting $1_\Gamma$ at the beginning of the bar tuple contracts this augmented row. The contraction acts only on the bar factor, so it commutes with the resolution differential and contracts each successive quotient
of the filtration. Since the filtration starts in nerve degree zero and exhausts the direct-sum total complex, the augmented total complex is acyclic.

By \cite[Lemma~B.2]{DeeleyWillett2025},
$\operatorname{Tot}^{\oplus}(P_\bullet\otimes_{\bZ\Gamma}-)$
preserves the quasi-isomorphisms $F_*$ and $\eta$. Hence
\[
 H_n(\cG;\underline{\bZ})
 \cong H_n(P_\bullet\otimes_{\bZ\Gamma}\bZ)
 = H_n(\Gamma;\bZ).
\]
\end{proof}

\begin{cor}\label{cor:connected-KT}
Let $Y$ be a path-connected countable CW complex. There is a locally compact Hausdorff second countable effective minimal \'etale groupoid $\cG_Y^{\mathrm{con}}$ with compact connected metrizable unit space such that
\[
H_n(\cG_Y^{\mathrm{con}};\underline{\bZ})
\cong H_n(Y;\bZ)\qquad(n\geq0),
\]
where the right-hand side is singular homology with integer coefficients. Moreover, $H_n(\cG_Y^{\mathrm{con}};\underline{\bZ})=0$ for $n<0$.
\end{cor}
\begin{proof}
Choose the countable group $\Gamma_Y$ from Theorem~\ref{thm:classical-KT} and let $T=\Gamma_Y$ with its left regular action. Set
\[
\cG_Y^{\mathrm{con}}=\Gamma_Y\cH\rtimes\Gamma_Y.
\]
The groupoid $\cH$ is principal and minimal. Its unit space $Z$ is connected and has more than one point, so it has no isolated points. The regular action is faithful, and Proposition~\ref{from G to TGxGamma} gives effectiveness and minimality. The unit space $Z^{\Gamma_Y}$ is compact, connected and metrizable. The finite-stage description gives local compactness, Hausdorffness and second countability. Finally, Theorem~\ref{thm: homology of jiangsu TH_Gamma J} yields
\[
H_n(\cG_Y^{\mathrm{con}};\underline{\bZ})
\cong H_n(\Gamma_Y;\bZ)\cong H_n(Y;\bZ)
\qquad(n\geq0),
\]
and the integral CM groups vanish in negative degrees. This proves the connected-unit-space assertion of Theorem~\ref{thm:groupoid-KT-main}(ii).
\end{proof}

\section{Almost elementariness of twisted groupoids and applications to $C^\ast$-algebras}\label{sec: ae}

In this section, we establish sufficient conditions for the twisted
groupoids introduced in Section~\ref{sec:twist-top-gro} to be almost elementary. We then
apply these results to obtain almost elementary groupoid models for
classifiable $C^\ast$-algebras and compute the $K$-theory of the resulting
algebras. We begin by recalling the framework of castles and towers
from \cite[Section~3]{M-W}.

\begin{defn} \label{defn:plurisection}
	Let $\cG$ be a groupoid. 
	A \emph{transverse system} 
	in $\cG$ is a disjoint collection $\cC$ of nonempty subsets in $\cG$ satisfying
	the following conditions: 
	\begin{enumerate}[label=(\roman*)]
		\item \label{defn:plurisection:unary} for any $C \in \cC$, we have $r(C), s(C), C^{-1} \in \cC$, and
		\item \label{defn:plurisection:binary} for any $C, D \in \cC$, we have $C D \in \cC \cup \{\varnothing\}$. 
	\end{enumerate}
	Given a transverse system $\cC$, we write $\cC^{(0)} := \left\{ C \in \cC \colon C \subseteq \cG^{(0)} \right\}$. 
\end{defn}
It is direct to see that  for a transverse system $\cC$, the union $\bigcup \cC$ is a groupoid with the unit space $\cC^{(0)}$ (see \cite[Lemma 3.2(5)]{M-W}). We refer to \cite[Lemma 3.2]{M-W} for additional basic properties for transverse systems.

\begin{defn} \label{defn:invariant-functions}
	Let $\cG$ be a groupoid and let $\cH$ be a subgroupoid of $\cG$. Define the equivalence relation $\sim_{\cH}$ on $\cG$ such that $x \sim_{\cH} y$ if and only if there are $z, w \in \cH \cup \cG^{(0)}$ such that $x = z y w$. 
\end{defn}

\begin{defn}\label{defn: towers and castles} 
	A \emph{castle} in $\cG$ is a transverse system $\cC$ that is finite and principal in the sense that the map $r \times s \colon \cC \to \cC^{(0)} \times \cC^{(0)}$, $C \mapsto (r(C) , s(C))$ is injective. 
	
	The members of $\cC^{(0)}$ are sometimes called the \emph{levels} of the castle $\cC$ or simply \emph{$\cC$-levels}, while
	the members of $\cC$ are sometimes called the \emph{ladders} of the castle $\cC$ or simply \emph{$\cC$-ladders}. 
	
	We say a castle is \emph{open} (respectively, \emph{closed}, \emph{clopen}, \emph{Borel}, \emph{compact} or \emph{precompact}) if each of its members is \emph{open} (respectively, \emph{closed}, \emph{clopen}, \emph{Borel}, \emph{compact} or \emph{precompact}) in $\cG$. 
			
	Let $\sim_{\cC}$ be the equivalence relation. Then the equivalence classes of $\sim_{\cC}$ are called the \emph{towers} in $\cC$ or simply \emph{$\cC$-towers}. 
	In particular, if $\sim_{\cC}$ has at most one equivalence class, then $\cC$ itself may also be called a \emph{tower}. The \emph{height} of a tower $\mathcal T$ is its number of levels,
$\lvert\mathcal T^{(0)}\rvert$.
\end{defn}

Let $K\subseteq \cG$ be a compact set and $\cC$ a castle. We define the \emph{$K$-shrinking} of $\cC$ by 
	\begin{align*}
		\cC^{-K} := \left\{ C \in \cC \colon \left( K \cup K^{-1} \right) C \subseteq \bigcup \cC \text{ and }  C \left( K \cup K^{-1} \right) \subseteq \bigcup \cC \right\} \; .
	\end{align*}
which is  also a castle by \cite[Lemma 5.2]{M-W}.
\begin{defn}
    Let $K\subseteq \cG$ be a compact set. We say a castle $\cC$ is $K$-\textit{extendable} to a castle $\cD$ if $\cC\subseteq \cD^{-K}$.
\end{defn}

\begin{rem}\label{rmk: extendibility}
    Suppose the compact set $K$ is symmetric, i.e., $K=K^{-1}$. Then, using the fact $\cC$ is a castle, it is straightforward to verify (see \cite[Remark 5.4]{M-W}) that $\cC$ is $K$-extendable to $\cD$ if and only if $\cC \subseteq \cD$ and $K\cdot \bigcup \cC\subseteq \bigcup \cD$.
\end{rem}

We then recall the groupoid subequivalence relation. Let $\cG$ be a groupoid. An $S\subset \cG$ is said to be an $s$-section if there exists an open set $U\subset \cG$ containing $S$ and $s: U\to \cG$ is a homeomorphism onto an open set. One similarly can define $r$-section. Note that a set $B$ is a bisection if and only if $B$ is both a $s$-section and $r$-section.

\begin{defn}[{\cite[Section 7]{M-W}}] \label{defn: groupoid subequivalence}
    Let $\cG$ be a groupoid, $K$ be a subset in $\GU$ and $U, V$ be open subsets in $\GU$. We write
    \begin{enumerate}[label=(\roman*)]        \item $K\prec_\cG U$ if there 
    is an open $s$-section $A$ such that $K \subseteq r(A)$ and $s(A) \subseteq U$. 
        \item $U\precsim_\cG V$ if $K\prec_\cG V$ holds for every compact subset $K\subseteq U$.
        \end{enumerate}
\end{defn}

We then recall the definition of almost elementariness of groupoids with compact unit spaces.

\begin{defn}\cite[Definition 7.6]{M-W}\label{defn: AE} 
	Let $\cG$ be a locally compact Hausdorff \'{e}tale groupoid with a compact unit space. 
	We say that $\cG$ is \emph{almost elementary}
	if for any compact set $K\subseteq \cG$,  
	 any finite open cover $\cV$ of $\cU$, and any non-empty open set $O$ in $\GU$,
	there is an open castle $\cC$ 
	satisfying 
	\begin{enumerate}[label=(\roman*)]
		\item $\cC$ is $K$-extendable to an open castle $\cD$; 
		\item $\cC^{(0)}$ refines $\cV$; 
        \item $\cC$ is non-empty.
		\item   $\cG^{(0)}\setminus( \bigcup \cC^{(0)})\prec_{\cG}O$. 
	\end{enumerate}
\end{defn}

\begin{lem}\label{lem: product castle}
    Let $\cH$ be a groupoid and $T$ a countable index set. Let $F\subset T$ be a finite set. For each $t\in F$, denote by $\cC_t$  a castle in $\cH$. Then the family
    \[\cD=\{\prod_{t\in F}C_t\times \prod_{t\in T\setminus F}\cH^{(0)}: C_t\in \cC_t, t\in F\}\]
    is a castle in $T\cH$. If each $\cC_t$ is open, then so is $\cC$.
\end{lem}
\begin{proof}
    First, let $D=\prod_{t\in F}C_t\times \prod_{t\in T\setminus F}\cH^{(0)}\in \cD$. Then $s(D)=\prod_{t\in F}s(C_t)\times \prod_{t\in T\setminus F}\cH^{(0)}\in \cD$. Similarly, one also has $r(D), D^{-1}\in \cD$ as well. Now let  $D_i=\prod_{t\in F}C^i_t\times \prod_{t\in T\setminus F}\cH^{(0)}\in \cD$ for $i=1,2$. Then 
    \[D_1\cdot D_2=\prod_{t\in F}(C^1_t\cdot C^2_t)\times \prod_{t\in T\setminus F}\cH^{(0)}\in \cD\cup\{\emptyset\}\]
    because each $C^1_t\cdot C^2_t\in \cC_t\cup \{\emptyset\}$. Therefore, $\cD$ is a transverse system. 

    Now suppose $D_1, D_2\in \cD$ satisfy $(r(D_1), s(D_1))=(r(D_2),s(D_2))$. This entails that $s(C^1_t)=s(C^2_t)$ and $r(C^1_t)=r(C^2_t)$ for each $t\in F$. Therefore, $C^1_t=C^2_t$ holds for each $t\in F$ as $\cC_t$ is a castle. Thus, one has $D_1=D_2$. This verifies that $\cD$ is a castle. Moreover, by definition, if each $\cC_t$ is open, then so is $\cD$.
\end{proof}

\begin{lem}\label{lem: vertical permanance of ae}
    Let $\cH$ be a minimal second countable groupoid with an infinite compact unit space. Suppose $\cH$ is almost elementary and $T$ a countable index set (could be finite). Then the groupoid $\cG=T\cH$ is also almost elementary. 
\end{lem}
\begin{proof}
    Let $K\subset \cG$ be a compact set, $\cV$ a finite open cover of $\cG^{(0)}=\prod_{t\in T}\cH^{(0)}$, and an open set $O\subset \cG^{(0)}$. Without loss of generality, one may assume that there exists a finite $F\subset T$ such that $K= \prod_{t\in F}K_t\times \prod_{t\in T\setminus F}\cH^{(0)}$ in which each $K_t\subset \cH$ is a compact set.  Moreover, one may also assume  $O=\prod_{t\in F}O_t\times \prod_{t\in T\setminus F}\cH^{(0)}$ where each $O_t$ is open in $\cH^{(0)}$. Since $\cH$ is second countable, the groupoid $\cG=T\cH$ is second countable as well and thus metrizable. We enumerate $T$ by $T=\{t_1,t_2,\dots\}$ and set $F=\{t_1,\dots, t_n\}$.  Equipped with $\cG^{(0)}=\prod_{t\in T}\cH^{(0)}$ with the metric defined by
    $d_{\cG^{(0)}}(u, v)=\sum_{m=1}^\infty 2^{-m}d_{\cH^{(0)}}(u_{t_m}, v_{t_m})$.   Let $\varepsilon_0$ be the Lebesgue number of the cover $\cV$ of $\cG^{(0)}$ with respect to this metric $d$. Moreover, without loss of generality, one may assume $F$ is large enough such that $\sum_{m=n+1}^\infty 2^{-m}d_{\cH^{(0)}}(u_{t_m}, v_{t_m})<\varepsilon_0/2$.

    For each $t\in F$, we choose a non-empty open set $U_t$ such that $U_t\subset \overline{U_t}\subset O_t$. Then, because $\cH$ is minimal, there exists a family of open bisections $B_{t, 1},\dots, B_{t, m_t}$ such that $s(B_{t, j})\subset U_t$ for any $1\leq j\leq m_t$ and $\bigcup_{j=1}^{m_t}r(B_{t, j})=\cH^{(0)}$. Define an integer $L_t=\prod_{s\in F, s\neq t}m_s$. Because $\cH$ is almost elementary, it follows from \cite[Theorem 6.3]{M-W} that $\cH$ is effective. This, together with the minimality of $\cH$, allows us to choose an open tower $\cT_t$ such that $\bigcup \cT^{(0)}_t\subset O_t\setminus \overline{U_t}$ and its height $|\cT^{(0)}_t|=L_t$.
    
      Since $\cH$ is almost elementary, for each $t=t_m\in F$ ($m\leq n$), there exists an open castle $\cC_t$ and $\cD_t$ such that
    \begin{enumerate}[label=(\roman*)]
        \item\label{coordinatewise extendability} $\cC_t\subset \cD_t^{-K_t}$;
        \item\label{coordinatewise small level} $\operatorname{diam}_{\cH^{(0)}}(C)<2^{-m-1}\varepsilon_0$ for any $C\in \cC_{t}^{(0)}$ and $t=t_m$ for $1\leq m\leq n$;
        \item\label{coordinatewise small remainder} $\cH^{(0)}\setminus \bigcup \cC^{(0)}_t\prec_{\cH} E_t$ for a level $E_t\in \cT^{(0)}_t$.
    \end{enumerate}
Define $\cC=\{\prod_{t\in F}C_t\times \prod_{t\in T\setminus F}\cH^{(0)}: C_t\in \cC_t, t\in F\}$ and $\cD=\{\prod_{t\in F}D_t\times \prod_{t\in T\setminus F}\cH^{(0)}: D_t\in \cD_t: t\in F\}$, which are open castles by Lemma \ref{lem: product castle}. Then, it is straightforward to see $\cC\subset \cD^{-K}$ by the condition \ref{coordinatewise extendability}. Let $C=\prod_{t\in F}C_t\times\prod_{t\in T\setminus F}\cH^{(0)}\in \cC^{(0)}$. Then  the condition \ref{coordinatewise small level} shows that $\operatorname{diam}_{\cG^{(0)}}(C)<\varepsilon_0$. Therefore, one has $\cC^{(0)}$ that refines the cover $\cV$.

Finally, for $t\in F$, denote by $P_t=\cH^{(0)}\setminus \bigcup \cC^{(0)}_t$ and 
\[R_t=P_t\times \prod_{s\in F, s\neq t}\cH^{(0)}\times \prod_{s\in T\setminus F}\cH^{(0)}\] 
for simplicity. Observe that
$\cG^{(0)}\setminus\bigcup\cC^{(0)}\subseteq\bigcup_{t\in F}R_t$.
Since $\cT_t$ is a tower, condition~\ref{coordinatewise small remainder}
implies that $P_t\prec_{\cH}E_t$ for every level $E_t\in\cT_t^{(0)}$.
Write
\[
  I_t=\prod_{s\in F\setminus\{t\}}\{1,\dots,m_s\}.
\]
Since $|I_t|=L_t$, index the levels of $\cT_t$ by
$E_t^{k}$, where $k=(k_s)_{s\in F\setminus\{t\}}\in I_t$.
For each $k\in I_t$, choose an open $s$-section $A_t^{k}$
such that $P_t\subseteq r(A_t^{k})$ and
$s(A_t^{k})\subseteq E_t^{k}$. Define
\[
  Q_t=\bigcup_{k\in I_t}
  \left(
    A_t^{k}
    \times\prod_{s\in F\setminus\{t\}}B_{s,k_s}
    \times\prod_{s\in T\setminus F}\cH^{(0)}
  \right).
\]
which is verified to be a $s$-section  and, by definition, one has $R_t\subset r(Q_t)$ and 
\[s(Q_t)\subset( \bigcup \cT_t^{(0)})\times \prod_{s\in F, s\neq t}U_s\times\prod_{s\in T\setminus F}\cH^{(0)},\]
which implies that 
\[R_t\prec_\cG ( \bigcup \cT_t^{(0)})\times \prod_{s\in F, s\neq t}U_s\times\prod_{s\in T\setminus F}\cH^{(0)}:=S_t\subset O.\] In addition, by our construction, for $t_1\neq t_2\in F$, one actually has $S_{t_1}\cap S_{t_2}=\emptyset$. Therefore, we have 
$\cG^{(0)}\setminus \bigcup \cC^{(0)}\prec_\cG O$
by \cite[Remark 7.2(9)]{M-W}. Thus, $\cG$ is also almost elementary.
\end{proof}

However, for general countable discrete group $\Gamma$, we do not know in general whether almost elementariness of $\cH$ implies that of $\Gamma\cH\rtimes\Gamma$. Nevertheless, we still have the following results on groupoid strict comparison and almost elementariness whenever $\cH$ comes from partial dynamics.

\begin{lem}\label{lem: basic s-section}
   Let a discrete group $\Gamma$ act on a topological groupoid $\cH$
by topological groupoid automorphisms, and write
$\cG=\cH\rtimes\Gamma$. If $A\subseteq\cH$ is an open $s$-section,
then for every $\gamma\in\Gamma$ the sets
\[
 \gamma\cdot A:=\{\gamma\cdot g:g\in A\}
 \quad\text{and}\quad
 A_\gamma:=A\times\{\gamma\}
\]
are open $s$-sections in $\cH$ and $\cG$, respectively.
\end{lem}
\begin{proof}
The first claim for $\gamma A$ follows from the fact $\gamma\in \Aut(\cH)$.
For the second claim on $A_\gamma$, it is straightforward to see $A_\gamma$ is open as $A$ is open. Therefore, $s(A_\gamma)$ is open because $s$ is a local homeomorphism. Then it is left to show the restriction of $s$ on $A_\gamma$ is injective. Indeed, suppose $(h_1, \gamma), (h_2, \gamma)\in A_\gamma$ satisfying $(\gamma^{-1}\cdot s(h_1), 1_\Gamma)=(\gamma^{-1}\cdot s(h_2),1_\Gamma)$. Then necessarily one has $s(h_1)=s(h_2)$, which implies $h_1=h_2$ since $A$ itself is an $s$-section. 
\end{proof}

Let $\cG=\Gamma\cH\rtimes \Gamma$ and $F\subset \Gamma$ be a finite set.  Let $A\subset \cG^{(0)}=\prod_{\gamma\in \Gamma}\cH^{(0)}$. We denote by $\pi_F: \cG^{(0)}\to \prod_{\gamma\in F}\cH^{(0)}$ the usual projection. Let $M(\cG)$ denote the set of
$\cG$-invariant regular Borel probability measures on $\cG^{(0)}$.

\begin{defn}
    A minimal \'etale groupoid $\cG$ with compact unit space has
\emph{groupoid strict comparison} if, for every compact set
$A\subseteq\cG^{(0)}$ and every nonempty open set
$B\subseteq\cG^{(0)}$, the condition
\[
\mu(A)<\mu(B)\qquad\text{for every }\mu\in M(\cG)
\]
implies $A\prec_{\cG}B$. Equivalently, under this condition there
is an open $s$-section $S\subseteq\cG$ such that
$A\subseteq r(S)$ and $s(S)\subseteq B$.
\end{defn}

\begin{prop}\label{prop: permanance gsc}
    Let $\cH$ be a minimal second countable almost elementary groupoid with an infinite compact unit space and $\Gamma$ a countable discrete group. For $\cG=\Gamma\cH\rtimes \Gamma$, suppose
    $M(\cG)=M(\Gamma\cH)=\{\mu^\Gamma: \mu\in M(\cH)\}$, where $\mu^\Gamma$ denotes the product measure.
    Then $\cG$ has the groupoid strict comparison.
\end{prop}
\begin{proof}
    Let $A\subset \cG^{(0)}$ be a compact set and $B\subset \cG^{(0)}$ an open set satisfying $\mu^\Gamma(A)<\mu^\Gamma(B)$ for any $\mu\in M(H)$. 
    holds for any $\mu^\Gamma\in M(\cG)=M(\Gamma\cH)$. Then it follows from \ref{lem: vertical permanance of ae} that $\Gamma\cH$ is almost elementary and thus has groupoid strict comparison by \cite[Theorem 8.13]{M-W}. This implies that there exists an open $s$-section $S\subset \Gamma\cH$ witnessing that $A\subset r(S)$ and $s(S)\subset B$. However, $S\times\{1_\Gamma\}$ is an open $s$-section in $\cG$ by Lemma \ref{lem: basic s-section} and thus $A\prec_\cG B$.
\end{proof}

\begin{defn}
    A \emph{partial action} $\beta$ of a discrete group $\Lambda$ on a
topological space $X$ consists of open sets $D_g\subseteq X$ and
homeomorphisms $\beta_g\colon D_{g^{-1}}\to D_g$ for $g\in\Lambda$,
satisfying the following conditions.
\begin{enumerate}
    \item $D_e=X$ and $\beta_e=\operatorname{id}_X$, where $e$ is
    the identity of $\Lambda$.
    \item $\beta_{g^{-1}}=\beta_g^{-1}$ for every $g\in\Lambda$.
    \item For every $g,h\in\Lambda$ and every $x\in D_{h^{-1}}$
    such that $\beta_h(x)\in D_{g^{-1}}$, we have
    $x\in D_{(gh)^{-1}}$ and
    \[
        \beta_g(\beta_h(x))=\beta_{gh}(x).
    \]
\end{enumerate}
\end{defn}

\begin{thm}\label{thm: infinite group ae}
   Let $\cH=X\rtimes_\beta \Lambda$ be a transformation groupoid arising from a minimal free partial action $\beta$ on an infinite compact metrizable space $X$  by a countable amenable discrete group $\Lambda$ such that 
   \begin{enumerate}[label=(\roman*)]
       \item\label{big domain} the partial action $\beta$ is obtained from a restriction of a minimal free uniquely ergodic global action $\alpha: \Lambda\curvearrowright X$ such that for each $g\in \Lambda$, the domain $D_{g^{-1}}$ is co-finite, i.e. $X\setminus D_{g^{-1}}$ is finite; 
       \item\label{ae} the global action $\alpha$ is almost finite.
   \end{enumerate}
   Let $\Gamma$ be a countable amenable discrete group. Then the groupoid $\cG:=\Gamma\cH\rtimes \Gamma$ is almost elementary, and $M(\cG)$ is a singleton. 
\end{thm}
\begin{proof}
    For the global action $\alpha:\Lambda\curvearrowright X$, it is direct to see the groupoid $\Gamma(X\rtimes_\alpha \Lambda)\rtimes \Gamma$ is isomorphic to the transformation groupoid $X^\Gamma\rtimes (\Lambda \wr_\Gamma \Gamma)$ arising from a global action $\bar{\alpha}: \Lambda \wr_\Gamma \Gamma\curvearrowright X^\Gamma$ via the map
    \[\Phi:((x, g), \gamma)\mapsto ((x, (g, \gamma))\]
    in which $x\in X^\Gamma$ and $g\in \bigoplus_{\Gamma}\Lambda$. By assumption $\alpha$ is uniquely ergodic, minimal and free. We denote by $\mu$ the unique $\Lambda$-invariant probability measure for $\alpha$. Then it follows from the same proof of \cite[Theorem 5.5]{WuZhaoMa2026}, Proposition \ref{from G to TGxGamma}  that $X^\Gamma\rtimes (\Lambda \wr_\Gamma \Gamma)$  is minimal and uniquely ergodic. The unique measure is exactly the product measure $\mu^\Gamma$. In this case, the action $\bar{\alpha}: \Lambda \wr_\Gamma \Gamma\curvearrowright X^\Gamma$ has the small boundary property.
    
    Moreover, we claim that $\bar{\alpha}$ is essentially free. Indeed, first, explicitly, the action $\bar{\alpha}$ is of the form
\begin{equation}\label{eq4}
   ((b,\gamma)\cdot x)_t=\alpha_{b(t)}(x_{\gamma^{-1}t}) 
\end{equation}
     Now denote by $0$ the identity element of $\bigoplus_\Gamma\Lambda$. Let $(b,\gamma)\neq (0, 1_\Gamma)$ and $x\in X^\Gamma$ be such that $(b,\gamma)\cdot x=x$. If $\gamma=1_\Gamma$, then it follows from \eqref{eq4} that $\alpha_{b(t)}(x_t)=x_t$ for any $t\in \Gamma$.  However, since $b\neq 0$, there exists $b(t)$ is not the identity. This is a contradiction to the freeness of the action $\alpha$ on $X$. Thus $\gamma\neq 1_\Gamma$ and it follows from \eqref{eq4} that $x_{1_\Gamma}=\alpha_{b(1_\Gamma)}(x_{\gamma^{-1}})$. Then because $\gamma^{-1}$ is not $1_\Gamma$, by Fubini's theorem, one has
     \[\mu^\Gamma(\operatorname{stab}((b,\gamma)))\leq \mu^\Gamma\{x: x_{1_\Gamma}=\alpha_{b(1_\Gamma)}(x_{\gamma^{-1}})\}\leq \int_X\mu(\{\alpha_{b(e)}(z)\})d\mu(z)=0.\]
This implies that the global action $\bar{\alpha}: \Lambda\wr_\Gamma \Gamma\curvearrowright X^\Gamma$ is essentially free. Then it follows from \cite[Corollary 3.7]{GGGKN} that $\bar{\alpha}$ is almost finite in measure. This means, for any finite $F\subset \Lambda\wr_\Gamma\Gamma$ and $\varepsilon>0$, there exists an open (dynamical) castle $\{(T_i, V_i):i\in I\}$ in the sense of \cite{D} such that 
\begin{enumerate}[label=(\roman*)]
    \item\label{folner} $|\bigcap_{s\in F}s^{-1}T_i|>(1-\varepsilon/2)|T_i|$ for each $i\in I$;
    \item $\operatorname{diam}(sV_i)<\epsilon$ for each $i\in I$ and $s\in T_i$;
    \item\label{small measure} $\mu^\Gamma (X^\Gamma\setminus \bigsqcup_{i\in I} T_iV_i)<\varepsilon/2$.
\end{enumerate}
    Moreover, the image of the subgroupoid  $\cG$ under $\Phi$ is also a subgroupoid of $X^\Gamma\rtimes (\Lambda\wr_\Gamma \Gamma)$, which arises from a partial dynamical system $\bar{\beta}:\Lambda\wr_\Gamma \Gamma\curvearrowright X^\Gamma$ such that for $\eta=(b, \gamma)\in \Lambda\wr_\Gamma \Gamma$,  the condition \ref{big domain} implies that $D_{\eta^{-1}}=\bigcap_{t\in \supp(b)}\pi^{-1}_{\gamma^{-1} t}(D_{b(t)^{-1}})$, which is of full $\mu^\Gamma$-measure because each $D_{b(t)^{-1}}$ is co-finite.

Then for each $i\in I$, define $B_i=V_i\cap \bigcap_{s\in T_i}D_{s^{-1}}$. Write $S_i=\bigcap_{s\in F}s^{-1}T_i$ for simplicity. Then, using \cite[Remark 3.6]{MWmodel2026} the family $\{(S_i, B_i):i\in I\}$ and $\{(T_i, B_i):i\in I\}$ yields two open castles $\cC$ and $\cD$ such that 
\begin{enumerate}
    \item $\cC$ is $K_F$-extendable to $\cD$ by \cite[Lemma 3.7]{MWmodel2026}, where $K_F=\{(gx,g,x): g\in F,x\in D_{g^{-1}}\}$.
    \item $\GU\setminus \bigsqcup\cC^{(0)}=X^\Gamma\setminus \bigsqcup_{i\in I}S_iB_i$.
\end{enumerate}
Thus, because each  $D_{s^{-1}}$ is of full measure, one has
\[\mu^\Gamma(\GU\setminus \bigsqcup\cC^{(0)})\leq \varepsilon/2+\varepsilon/2=\varepsilon\]
by conditions \ref{folner} and \ref{small measure}. This implies that $\cG$ is almost elementary in measure in the sense of \cite[Definition 5.7]{M-W}. 
Finally, it follows from the same proof of \cite[Lemma 4.1]{MWmodel2026} that $M(\Gamma\cH\rtimes\Gamma)=M_{\bar{\alpha}}(X^\Gamma)=\{\mu^\Gamma\}$, which is a singleton. Moreover, observe that $M(\Gamma\cH)=\{\mu^\Gamma\}$ as well. Then it follows from \cite[Theorem 8.13]{M-W} and Proposition \ref{prop: permanance gsc} that $\cG$ is almost elementary. 
\end{proof}

\begin{cor}\label{GHG is ae}
    Let $\cH$ be the groupoid model for the Jiang--Su algebra $\cZ$ (cf. \S \ref{sec:connected-unit-space}) and $\Gamma$ a countable discrete amenable group. Then $\Gamma\cH\rtimes \Gamma$ is amenable, minimal, uniquely ergodic (i.e., having a unique invariant measure), essentially principal, and almost elementary. Therefore, its $C^*$-algebra $A=C^*_r(\Gamma\cH\rtimes \Gamma)$ is $\cZ$-stable, has a unique trace, and is classifiable by its ordered $K$-theory.
\end{cor}
\begin{proof}
Recall that $\cH=X\rtimes_\beta\bZ$ as a transformation groupoid arising from a minimal partial dynamical system satisfies the assumptions of Theorem \ref{thm: infinite group ae} by \cite[Proposition 3.10, Corollary 3.12]{MWmodel2026}. Thus,  almost elementariness of $\Gamma\cH\rtimes \Gamma$ follows from Theorem \ref{thm: infinite group ae}. Because $\Gamma$ is amenable and $\cH$ is amenable, the groupoid $\Gamma\cH\rtimes \Gamma$ is amenable by \cite[Proposition II.3.9]{Renault1980}. In addition,  $\Gamma\cH\rtimes \Gamma$ is minimal by Proposition \ref{from G to TGxGamma}.
    Therefore, it follows from \cite[Corollary 13.13]{M-W} that
    $A=C^*_r(\Gamma\cH\rtimes \Gamma)$ is $\cZ$-stable and thus classifiable by the Elliott invariants by \cite{CGSTW,EGLN,GLN2020a,GLN2020b,TWW}. On the other hand, by \cite[Corollary 1.2]{neshveyev2013kms}, the $C^*$-algebra $A$ has only the unique trace because $M(\Gamma\cH\rtimes \Gamma)$ is a singleton and $\Gamma\cH\rtimes \Gamma$ is essentially principal. Therefore, its Elliott invariant is determined by $(K_0(A), K_0(A)^+, [1_A], K_1(A))$.
\end{proof}
We proceed now to show that a large class of classifiable $C^*$-algebras can be realized as such reduced groupoid $C^*$-algebras by looking at the $K$-theory of $C^*_r(\Gamma\cH\rtimes \Gamma)$, which  can be calculated using \cite[Corollary 2.5]{CEKN24} and the fact that amenable groups satisfy the Baum--Connes conjecture with coefficients \cite{HigsonKasparov2001Etheory}.

\begin{thm}\label{thm: K-group isomorphism}
        Let $\cH$ be the groupoid model for the Jiang--Su algebra $\cZ$ (cf. \S \ref{sec:connected-unit-space}) and $\Gamma$ a countable discrete amenable group. Then 
        \[ K_j(C^\ast_r(\Gamma\cH\rtimes \Gamma)) \cong K_j(C^\ast_r(\Gamma)), ~~ j=0,1 \]
        induced by the canonical embedding map $\iota: C^*_r(\Gamma)\to C^*_r(\Gamma\cH\rtimes\Gamma)$. 
        In particular, we have 
        \[ K_j(C^\ast_r(\Gamma\cH\rtimes \Gamma)) \otimes_{\bZ} \bC \cong \bigoplus_{i\geq 0} H_{2i+j}(\Gamma; F\Gamma) \cong \bigoplus_{i\geq 0} \bigoplus_{\substack{[\gamma_n] \text{ is a finite} \\\text{ conjugacy class} \\ \text{ of }\Gamma}} H_{2i+j}(Z(\gamma_n); \bC) , ~~j=0,1.\]
        where $F\Gamma$ is the complex vector space generated by finite-order elements in $\Gamma$, on which $\Gamma$ acts by conjugation (so $F\Gamma = \bC$ if $\Gamma$ is torsion-free).
As a consequence, for every countable discrete amenable group $\Gamma$, there exists a minimal almost elementary groupoid $\Gamma\cH\rtimes\Gamma$ with $M(\Gamma\cH\rtimes\Gamma)$ a singleton such that the stably finite classifiable $C^*$-algebra $A=C^*_r(\Gamma\cH\rtimes\Gamma)$ realizes the $K$-groups of $C^*_r(\Gamma)$.
\end{thm}
\begin{proof}
The scalar inclusion homomorphism $\mathbb C\to\mathcal Z$ induces a $KK$-equivalence by \cite[Lemma~2.11]{JiangSu1999}, while by \cite[Corollary~9.2]{HigsonKasparov2001Etheory}, the amenable group $\Gamma$ satisfies the Baum--Connes conjecture with coefficients. Applying \cite[Corollary 2.5]{CEKN24}, we see that the canonical inclusion 
\[\iota:C^*_r(\Gamma)\to A=(\bigotimes_{t\in \Gamma}\cZ)\rtimes\Gamma\]
induces a $K$-theoretical isomorphism
\[\Phi=K_j(\iota): K_j(C^*_r(\Gamma))\to K_j(C_r^*(\Gamma\cH\rtimes\Gamma))\]
for $j=0,1$.
Again since $\Gamma$ satisfies the Baum--Connes conjecture, the second isomorphism (the one involving homology) follows from \cite[Theorem~7.3 and Proposition~7.4]{BaumConnesHigson1994}. 
\end{proof}
The next proposition describes the positive part of $K_0$-group of $A=C^*_r(\Gamma\cH\rtimes\Gamma)$.

\begin{prop}\label{prop: positive cone}
    Let $\cH$ be the groupoid model for the Jiang--Su algebra $\cZ$  and $\Gamma$ a countable discrete amenable group. Denote by $\tau$ the unique trace  for $A=C^*_r(\Gamma\cH\rtimes\Gamma)$. Then one has 
    \[K_0(A)^+=\{0\}\cup\{x\in K_0(A):\tau_*(x)>0\},\]
    where $\tau_*([p])=\tau(p)$. Moreover, denote by $\iota: C^*_r(\Gamma)\to A$ the canonical map and $\Phi=K_0(\iota)$ the isomorphism in Theorem \ref{thm: K-group isomorphism}. Then one has
    \[K_0(A)^+=\Phi(\{0\}\cup \{x\in K_0(C^*_r(\Gamma)): (\tau_\Gamma)_*(x)> 0\})\]
    in which $\tau_\Gamma$ denotes the canonical trace on $C^*_r(\Gamma)$.
\end{prop}
\begin{proof}
First, recall that since $A$ is $\cZ$-stable, it has strict comparison for projections \cite{Rordam2004stable}. Then $\tau_*([p]-[q])>0$ implies that there exists a $q'\leq p$ such that $q'$ is Murray-von Neumann equivalent to $q$. Thus $[p]-[q]=[p-q']\in K_0(A)^+$ and hence we obtain teh first equation in the statement.

    The second equation in the statement then follows from the first in view of Theorem~\ref{thm: K-group isomorphism} and the observation that $\tau\circ\iota=\tau_\Gamma$. To prove the observation, write $A=(\bigotimes_{t\in \Gamma}\cZ)\rtimes \Gamma$ and denote by $E:A\to \bigotimes_{t\in \Gamma}\cZ=\cZ$ the canonical conditional expectation. Observe that $\tau\circ E$ is still a trace on $A$, and thus $\tau\circ E=\tau$
    because $\tau$ is the unique trace on $A$. This implies that $\tau(u_t)=0$ for any $t\in \Gamma\setminus \{1_\Gamma\}$ and thus $\tau\circ \iota =\tau_\Gamma$. 

\end{proof}

In the same way, we are also able to realize the $K$-groups of $C^*_r(\Gamma)$ for amenable groups $\Gamma$ by unital Kirchberg algebras arising from purely infinite groupoids, namely $\Gamma\cG_{E_{\infty}}\rtimes\Gamma$.

\begin{thm}\label{thm: pure inf}
    Let $\cG_{E_{\infty}}$ denote the groupoid model for $\cO_\infty$ in Section \S \ref{Cuntz algebras and their groupoid models}. Let $\Gamma$ be a countable discrete amenable group. Then $\Gamma\cG_{E_{\infty}}\rtimes \Gamma$ is a minimal, effective, amenable, purely infinite groupoid and thus almost elementary. Then $A=C^*_r(\Gamma\cG_{E_{\infty}}\rtimes \Gamma)$ is a unital Kirchberg algebra satisfying the UCT, and thus classifiable by the $K$-theory. 
\end{thm}
\begin{proof}
Minimality, effectivity, and pure infiniteness of $\Gamma\cG_{E_{\infty}}\rtimes \Gamma$ are obtained from Proposition \ref{from G to TGxGamma} and \ref{GT purely infinite}. Then \cite[Proposition 5.2]{MWmodel2026} shows that $\Gamma\cG_{E_{\infty}}\rtimes \Gamma$ is also almost elementary. Then it follows from \cite[Theorem A]{M4} that the unital $C^*$-algebra $A=C^*_r(\Gamma\cG_{E_{\infty}}\rtimes \Gamma)$ is purely infinite and simple. Moreover, since $\Gamma$ is amenable and $\cG_{E_\infty}$ is amenable, so is $\Gamma\cG_{E_{\infty}}\rtimes \Gamma$. This implies that $A$ is nuclear and thus a unital Kirchberg algebra satisfying the UCT by \cite{Tu}. Then by Kirchberg-Phillips classification theorem (see, e.g., \cite{Phillips2000classification}) that $A$ is classified by the $K$-theory.
\end{proof}

\begin{thm}\label{thm: pure inf K}
   Let $\cG_{E_{\infty}}$ denote the groupoid model for $\cO_\infty$ in Section \S \ref{Cuntz algebras and their groupoid models}. Let $\Gamma$ be a countable discrete amenable group.  Then 
        \[ K_j(C^\ast_r(\Gamma\cG_{E_\infty}\rtimes \Gamma)) \cong K_j(C^\ast_r(\Gamma)), ~~ j=0,1 \]
        induced by the canonical embedding map $\iota: C^*_r(\Gamma)\to C^*_r(\Gamma\cG_{E_\infty}\rtimes\Gamma)$. 
        In particular, we have 
        \[ K_j(C^\ast_r(\Gamma\cG_{E_\infty}\rtimes \Gamma)) \otimes_{\bZ} \bC \cong \bigoplus_{i\geq 0} H_{2i+j}(\Gamma; F\Gamma) \cong \bigoplus_{i\geq 0} \bigoplus_{\substack{[\gamma_n] \text{ is a finite} \\\text{ conjugacy class} \\ \text{ of }\Gamma}} H_{2i+j}(Z(\gamma_n); \bC) , ~~j=0,1.\]
        where $F\Gamma$ is the complex vector space generated by finite-order elements in $\Gamma$, on which $\Gamma$ acts by conjugation (so $F\Gamma = \bC$ if $\Gamma$ is torsion-free).
As a consequence, for every countable discrete amenable group $\Gamma$, there exists a minimal effective purely infinite groupoid $\Gamma\cG_{E_\infty}\rtimes\Gamma$ such that the purely infinite classifiable $C^*$-algebra $A=C^*_r(\Gamma\cG_{E_\infty}\rtimes\Gamma)$ realizes the $K$-groups of $C^*_r(\Gamma)$.
\end{thm}
\begin{proof}
    The proof is the same as that of Theorem \ref{thm: K-group isomorphism}, for the unital embedding $\mathbb C\to \cO_\infty$ also gives rise to a $KK$-equivalence.
\end{proof}

\begin{ex}\label{ex: examples}
    Let $\Gamma$ be a countable discrete amenable group. Write $(K_0,K_1)=(K_0(C^*_r(\Gamma),K_1(C^*_r(\Gamma))$. Then the $K$-groups can be realized as follows:
\begin{enumerate}
\item \emph{Abelian groups.}
Let $\Gamma=\bZ^d\times F$, where $F$ is finite abelian.
If $d=0$, then $(K_0,K_1)\cong(\bZ^{|F|},0)$.
If $d\geq 1$, then
$(K_0,K_1)\cong(\bZ^r,\bZ^r)$, where $r=2^{d-1}|F|$. This follows from \cite[Theorem~23.1.3]{Bla98}.

\item \emph{Solvable Baumslag--Solitar groups.}
Let $\Gamma=\operatorname{BS}(1,n)=
\langle a,b\mid aba^{-1}=b^n\rangle$, where
$n\in\bZ\setminus\{0,1\}$. Then $(K_0,K_1)\cong\bigl(\bZ,\bZ\oplus \bZ/{|n-1|} \bZ\bigr)$. This is follows from \cite[Theorem~1]{PV18}.

\item \emph{Heisenberg lattices.}
For positive integers $d_1\mid\cdots\mid d_s$, let $H(d_1,\ldots,d_s)$
be the group generated by $z,x_1,y_1,\ldots,x_s,y_s$, subject to the
relations that $z$ is central, $[x_i,y_i]=z^{d_i}$, and generators
from different pairs commute. For $m\geq 1$, the pairs for $H(m)$
and $H(1,m)$ are, respectively,
\[
  \bigl(\bZ^3,\bZ^3\oplus \bZ/{m} \bZ\bigr)
  \qquad\text{and}\qquad
  \bigl(\bZ^{10}\oplus (\bZ/{m} \bZ)^2,\bZ^{10}\bigr).
\]
These follow from \cite[Example~2.4]{LP99}.

\item \emph{A finite extension of $H(1)$.}
Let $\Gamma=H(1)\rtimes_{\alpha}\bZ/{4}\bZ$, where a generator of $\bZ/{4}\bZ$ sends $x_1$ to $y_1$, sends $y_1$ to $x_1^{-1}$, and fixes $z$.
Then $(K_0,K_1)\cong(\bZ^5,\bZ^5)$. This is follows from \cite[Theorem~2.6]{Luc05}.

\item \emph{Lamplighter groups.}
Let $\Gamma=E\wr\bZ
=(\bigoplus_{k\in\bZ}E)\rtimes\bZ$, where $E$ is a
nontrivial finite group and $\bZ$ acts by the shift. Then $(K_0,K_1)\cong(\bigoplus_{k\geq 1}\bZ,\,\bZ)$. This is follows from \cite[Theorem~A]{FPV17},
\end{enumerate}
    
In particular, Corollary~\ref{GHG is ae} and Theorem~\ref{thm: K-group isomorphism} (or Theorems~\ref{thm: pure inf} and~\ref{thm: pure inf K}) show that each pair $(K_0,K_1)$ above is realized by the corresponding almost elementary \'etale groupoid.

\end{ex}

\bibliographystyle{alpha}
\bibliography{references.bib}

\end{document}